\documentclass[11pt]{amsart}
\usepackage[T1]{fontenc}
\usepackage{amsmath,amssymb}
\usepackage[varg]{txfonts}
\usepackage[dvipsnames]{xcolor}
\usepackage[linktocpage=true,colorlinks=true,linkcolor=Blue,citecolor=BrickRed,urlcolor=RoyalBlue]{hyperref}

\numberwithin{equation}{section}
\newtheorem{theorem}{Theorem}

\newtheorem{auxiliarytheorem}{Theorem}[section]
\newtheorem{lemma}[auxiliarytheorem]{Lemma}
\newtheorem{corollary}[auxiliarytheorem]{Corollary}
\newtheorem{proposition}[auxiliarytheorem]{Proposition}
\theoremstyle{remark}
\newtheorem{remark}[auxiliarytheorem]{Remark}
\DeclareMathOperator{\Tr}{Tr}
\newcommand{\dist}{\mathrm{dist}\,}

\title[Two-phase Bernoulli problems in Hilbert space]{Two-phase Bernoulli free boundary problems\\ in Hilbert space}
\author[D. M. Pellegrino]{Daniel M. Pellegrino}
\address{Departamento de Matem\'atica, Universidade Federal da Para\'iba, Jo\~ao Pessoa, PB, Brazil}
\email{daniel.pellegrino@academico.ufpb.br}

\author[E. V. Teixeira]{Eduardo V. Teixeira}
\address{Department of Mathematics, Oklahoma State University, 401 Mathematical Sciences,\newline\hspace*{\parindent}Stillwater, OK 74078, USA}
\email{eduardo.teixeira@okstate.edu}

\hypersetup{pdftitle={Two-phase Bernoulli free boundary problems in Hilbert space},pdfauthor={Daniel M. Pellegrino and Eduardo V. Teixeira}}

\begin{document}
\date{December 28, 2026}

\begin{abstract}
We initiate the study of two-phase Bernoulli free boundary problems
in infinite-dimensional Hilbert spaces. Our main result 
is an interior Lipschitz estimate for sign-changing solutions of a
singularly perturbed elliptic equation, uniform as the thickness of
the reaction layer tends to zero. Already for the Laplacian in $\mathbb{R}^n$,
our approach yields a direct proof of the two-phase Lipschitz
estimate without recourse to a monotonicity formula.

The first departures from the classical finite-dimensional theory
emerge in the Dirichlet problem itself. We characterize the
diffusions for which this problem on a fixed ball is uniquely
solvable for every Lipschitz profile and every bounded uniformly
continuous boundary datum. The geometry of the free boundary is
subtler still. By prescribing the interface and the incoming slope,
we construct a solution whose Lipschitz free boundary contains no
$C^1$ patch, despite unique two-plane blow-ups on compact sets at
every free boundary point. In a second example, the interface is
asymptotically flat almost everywhere with respect to Gaussian
perimeter, yet nowhere admits a tangent hyperplane in the Hilbert
norm.

\end{abstract}
\maketitle

\section{Introduction}\label{in:intro}

Consider two irrotational flows of equal density separated by a free streamline. In the absence of gravity, Bernoulli's law prescribes the difference of the squares of the speeds along the interface. This alone gives no bound on either speed. Estimating \emph{both} is one of the central issues in the theory of two-phase free boundary problems \cite{ACF}.

In the plane, these speeds are the one-sided slopes of the stream function. In the singular perturbation approach, familiar from flame propagation \cite{BCN,CafSP}, even the relation between the slopes is to be recovered in the limit. One solves a single elliptic equation with a reaction of order $\varepsilon^{-1}$ concentrated where $|u_\varepsilon|<\varepsilon$. The first task is to estimate the gradient independently of $\varepsilon$.

Our purpose is to obtain such an estimate and to initiate a study of the fine regularity of free boundaries in Hilbert space. Even the planar solutions suggest a metric dictated by the diffusion. We shall encounter an interface which is analytic in the intrinsic variables and has no tangent hyperplane anywhere in the Hilbert norm.

\subsection{The singular perturbation problem}
Let $D$ be a domain in a real separable Hilbert space $H$. We shall consider viscosity solutions of
\begin{equation}\label{in:equation}
 L_Q u_\varepsilon=\frac{\alpha}{\varepsilon}
       \beta\left(\frac{u_\varepsilon}{\varepsilon}\right)
       \quad\hbox{in }D,\qquad L_Qv=\Tr(QD^2v),
\end{equation}
where $\alpha,\varepsilon>0$ and $\beta$ is continuous, nonnegative, supported in $[-1,1]$, with mass $M=\int_{-1}^1\beta(s)\,ds>0$. We write $f_\varepsilon(s)=(\alpha/\varepsilon)\beta(s/\varepsilon)$. No sign condition is imposed on $u_\varepsilon$.

The diffusion $Q$ is a nonzero, nonnegative self-adjoint operator of trace class. Thus, in an orthonormal basis $(e_j)$ of eigenvectors, $Qe_j=q_je_j$, and
$$
 \Tr Q=\sum_jq_j<\infty,\qquad L_Qv=\sum_jq_j\,\partial_{e_je_j}v .
$$
The series converges absolutely for each twice continuously Fr\'echet differentiable test function $v$. We refer to \cite[Chapters~5--7]{Botelho} for the Hilbert space preliminaries and the spectral theorem. In the terminology of \cite[Definition~2.1]{ST}, $-L_Q$ is elliptic with both constants equal to one. A function satisfying $L_Qv=0$ will be called $Q$-harmonic.

As usual, $L_Qu\ge f(u)$ means that $L_Q\phi(x)\ge f(u(x))$ whenever a $C^2$ function $\phi$ touches $u$ from above at $x$. The reverse inequality is tested from below \cite{CIL,CKS,ST}. We write $\mathrm{BUC}(D)$ for the space of bounded uniformly continuous real functions on $D$, with the supremum norm. Each such function extends uniquely to $\overline D$. All balls are taken in the Hilbert norm unless otherwise indicated.

We wish to keep both $D$ and the datum $\varphi\in\mathrm{BUC}(\partial D)$ fixed as $\varepsilon\downarrow0$. Even on a ball, solvability for all Lipschitz profiles and arbitrary data in infinite dimensions depends on whether $\sum_j\sqrt{q_j}$ diverges. For $q_j=j^{-2}$ we can solve the problem for every $\varepsilon>0$, whereas for $q_j=j^{-4}$ smooth sign-changing data may preclude existence for every small $\varepsilon$. Our gradient estimate applies in either case.

\subsection{Uniform Lipschitz regularity}
Consider an increasing solution $u_\varepsilon(x)=v(\langle x,\nu\rangle)$, $\|\nu\|=1$, $\langle Q\nu,\nu\rangle>0$. Multiplying $\langle Q\nu,\nu\rangle v''=f_\varepsilon(v)$ by $2v'$ and integrating across the reaction layer gives
$$
 \langle Q\nu,\nu\rangle(a^2-b^2)=2\alpha M,
$$
where $b$ and $a$ are the slopes before and after the transition. Thus a fixed incoming slope is compatible with arbitrarily large outgoing slopes in directions of small diffusion. The quantity suggested by this computation is $\|Q^{1/2}Du_\varepsilon\|$.

Following the approach to the obstacle problem in \cite[Section~5]{ST}, put $H_0=(\ker Q)^\perp$. We say that $u$ has intrinsic gradient $D_Qu(x)\in H_0$ if
$$
 u(x+Q^{1/2}h)=u(x)+\langle D_Qu(x),h\rangle+o(\|h\|)
 \qquad(h\to0).
$$
For differentiable functions $D_Qu=Q^{1/2}Du$. On a ball $U$ set
$$
 [u]_{\mathrm{Lip}_Q(U)}
 =\sup\frac{|u(x+Q^{1/2}h)-u(x)|}{\|h\|},
$$
the supremum being over $h\ne0$ and $x,x+Q^{1/2}h\in U$. We denote the space of bounded continuous functions with finite seminorm by $W_Q^{1,\infty}(U)$.
Our main result is the following.

\begin{theorem}[Uniform $Q$-Lipschitz regularity]\label{gr:trace}
Let $u_\varepsilon\in\mathrm{BUC}(B_{2R})$ solve \eqref{in:equation} in a ball $B_{2R}\subset D$. Then $D_Qu_\varepsilon$ exists throughout $B_R$, $u_\varepsilon\in W_Q^{1,\infty}(B_R)$ and
\begin{equation}\label{in:grad}
 [u_\varepsilon]_{\mathrm{Lip}_Q(B_R)}^2
 \le 2\alpha M+
 \frac{25\pi^2\,\Tr Q}{4R^2}\big(\operatorname{osc}_{B_{2R}}u_\varepsilon\big)^2 .
\end{equation}
For each fixed $Q$ of rank at least two, the coefficient $2$ is optimal over the admissible profiles, even for sign-changing solutions converging uniformly to zero.
\end{theorem}

Here $\operatorname{osc}_U u=\sup_U u-\inf_U u$. The pointwise form of Theorem~\ref{gr:trace}, proved in Section~\ref{gr:sec}, is of independent interest already for the Laplacian.

\begin{corollary}[The Laplacian]\label{gr:laplacian}
Let $u$ be a bounded viscosity solution of $\Delta u=f(u)$ in $B_{2R}\subset\mathbb R^n$, where $f\colon\mathbb R\to[0,\infty)$ is continuous. Then, for $x\in B_R$,
$$
 |\nabla u(x)|^2\le 2\int_{\inf_{B_{2R}}u}^{u(x)} f(s)\,ds
 +\frac{25\pi^2 n}{4R^2}\big(\operatorname{osc}_{B_{2R}}u\big)^2 .
$$
In particular, if $\Delta u_\varepsilon=f_\varepsilon(u_\varepsilon)$, then
$$
 \|\nabla u_\varepsilon\|_{L^\infty(B_R)}^2
 \le 2\alpha M+\frac{25\pi^2 n}{4R^2}
 \big(\operatorname{osc}_{B_{2R}}u_\varepsilon\big)^2 .
$$
For $n\ge2$ the coefficient $2$ is optimal over the admissible profiles.
\end{corollary}

\begin{proof}
Take $H=\mathbb R^n$ and $Q=I$ in \eqref{gr:pointwise}. Then $D_Qu=\nabla u$ and $\Tr Q=n$. Apply the estimate on $B_{2r}$, $r<R$, where $u$ is uniformly continuous, and let $r\uparrow R$. The second assertion follows from $\int_{\mathbb R}f_\varepsilon=\alpha M$, and sharpness from Section~\ref{gr:sharp}.
\end{proof}

In a planar transition $2\alpha M$ is the \emph{difference} of two squared slopes. Either slope may be arbitrarily large. It is rather striking that this same $2\alpha M$ suffices to account for the reaction in a bound for the gradient itself, in any dimension and with no information on the geometry of the layer. One may concentrate the profile as much as one pleases, keeping its mass fixed. The dimension enters only through the oscillation term, whose order in $n$ is necessary even for harmonic functions.

In fact, at a point where $u_\varepsilon(x)\le-\varepsilon$, the estimate is exactly the one we obtain for harmonic functions, however close the transition layer may be.

For the Laplacian, Caffarelli, Jerison and Kenig \cite[Section~5]{CJK} obtained a uniform Lipschitz bound by means of their almost monotonicity formula. The proof of Corollary~\ref{gr:laplacian} uses no monotonicity formula. It rests on a local maximum principle for the quantity conserved along a planar transition.

Uniform gradient estimates underlie the passage to the free boundary \cite{LW,Kar}. For divergence form equations see \cite{MT,T08,PT}. Closely related problems arise in the optimal distribution of insulating material \cite{AAC,ACS,T05,T10}. For fully nonlinear equations we refer to \cite{T06,RT}, and to \cite{ART,AST} for degenerate equations and reactions along an obstacle. Singular absorption within a phase leads to a different regularity theory \cite{MoT,MQT,AT}.

In the fully nonlinear setting, Nascimento, Sobral and Teixeira \cite[Theorem~1.1]{NST} obtained the two-phase estimate for translation-invariant, uniformly elliptic equations $F(D^2u_\varepsilon)=f_\varepsilon(u_\varepsilon)$, with $F(0)=0$. In the unit ball they prove
$$
 \|\nabla u_\varepsilon\|_{L^\infty(B_{1/2})}
 \le C\big(\|u_\varepsilon\|_{L^\infty(B_1)}+\sqrt\alpha\big),
$$
where $C$ depends on the dimension, the ellipticity constants and the profile $\beta$. The convention $\beta\in C_c(-1,1)$ in \cite{NST} is immaterial here, since replacing $\beta(s)$ by $2\beta(2s)$ and $\varepsilon$ by $2\varepsilon$ leaves the equation unchanged. Their proof compares the solution with planar transitions. At successive scales one either gains decay of the oscillation or controls the slope of an approximating plane, in the spirit of De Silva and Savin \cite{DSS}. If the slopes become large, normalization by the slope makes the reaction correspondingly weak.

One might hope to apply this result on finite-dimensional sections and then let the dimension tend to infinity. Even for an injective $Q$, however, the least eigenvalue of the restricted diffusion tends to zero. We would need an estimate independent of both the dimension and the ellipticity ratio. There is a further difficulty. Restricting a solution to a section discards the transverse second derivatives.

For the trace operator the quantity we estimate directly is
$$
 \|D_Qu_\varepsilon\|^2-2\int_{-\infty}^{u_\varepsilon}f_\varepsilon(s)\,ds .
$$
Localizing Modica's argument \cite{Modica} produces a term of order $\varepsilon^{-1}$ where the cutoff varies. A quadratic function of $u_\varepsilon$ absorbs this term while leaving the coefficient of the primitive intact. As for the passage to sections, it suffices to approximate the nonlinear equation near a point where the proposed estimate fails. There the solution is strictly increasing in some direction, and a small translation in this direction compensates for the error in the equation.

\subsection{The Dirichlet problem}
Suppose now that $H$ is infinite dimensional and $Q$ injective. For $K\ge0$ consider $b\in\mathrm{BUC}(\mathbb R)$ satisfying
\begin{equation}\label{in:down}
 b(t)-b(s)\ge-K(t-s)\qquad(t\ge s).
\end{equation}
Write $P_n$ for orthogonal projection onto the first $n$ eigendirections and $Q_n$ for the corresponding restriction of $Q$. For bounded $D$ put
$$
 \Lambda_Q(D)=\sup_n\lambda_1(-L_{Q_n},P_nD),
$$
where $\lambda_1$ denotes the first Dirichlet eigenvalue. Comparison means that a subsolution below a supersolution on $\partial D$ stays below it in $D$. We take boundary values in $\mathrm{BUC}(\partial D)$ and solutions, subsolutions and supersolutions in $\mathrm{BUC}(\overline D)$.

\begin{theorem}[Comparison and existence]\label{sp:threshold}
On a ball $D$, comparison holds for every equation $L_Qu=b(u)$ satisfying \eqref{in:down} if and only if $K\le\Lambda_Q(D)$. For $K<\Lambda_Q(D)$ every boundary datum admits a unique solution.
\end{theorem}

The same conclusion holds on bounded domains with uniform support, as defined in Section~\ref{ex:section}. The endpoint deserves some attention. In finite dimensions, for a positive definite $Q$, the first eigenfunction and zero have the same trace and solve the equation with $b(s)=-\lambda_1s$ on their range, extended constantly beyond it. In infinite dimensions it is precisely the presence of directions of arbitrarily small diffusion that restores comparison at equality. Even then continuous dependence may fail. For $K=\Lambda_Q(D)<\infty$ and $b(s)=K(1-|s|)^+$, the solution with trace $1$ is identically $1$, whereas the solution with trace $1-\delta$ takes negative values for every $0<\delta<1$.

On a ball of radius $R$ we prove
\begin{equation}\label{sp:two}
 \frac{(\Tr\sqrt Q)^2}{4R^2}\le\Lambda_Q(B_R)
 \le\frac{\pi^2(\Tr\sqrt Q)^2}{4R^2},\qquad
 \Tr\sqrt Q=\sum_j\sqrt{q_j}.
\end{equation}
For $b=f_\varepsilon$ we may take $K=\alpha\,\mathrm{Lip}(\beta)/\varepsilon^2$. Failure of comparison alone leaves existence undecided. In fact one can lose solvability altogether.

\begin{corollary}\label{sp:fixed}
Suppose $H$ is infinite dimensional. Allow $Q$ to have a kernel. If $\Tr\sqrt Q=\infty$, \eqref{in:equation} on $B_R$ has a unique solution in $\mathrm{BUC}(\overline{B_R})$ for every Lipschitz profile, $\varepsilon>0$ and datum in $\mathrm{BUC}(\partial B_R)$. Otherwise one can fix a Lipschitz profile and smooth sign-changing data for which no such solution exists for any sufficiently small $\varepsilon$.
\end{corollary}

\subsection{From the solution to its free boundary}
Measuring $Q^{1/2}h$ by $\|h\|$, $h\in H_0$, gives a closed unit ball which is a compact ellipsoid in $H$ \cite[Chapters~6 and 7]{Botelho}. In infinite dimensions it has empty interior. Even bounded families of $Q$-harmonic functions need not be equicontinuous on ordinary balls. If $Q$ has infinite rank, put $x_i=\langle x,e_i\rangle$ and consider
$$
 v_j(x)=\sin(x_j/\sqrt{q_j})\cosh(x_1/\sqrt{q_1}),\qquad j\ge2 .
$$
On any fixed ball about zero these functions and their intrinsic gradients are uniformly bounded, although $v_j(\tfrac\pi2\sqrt{q_j}\,e_j)=1$ and $v_j(0)=0$.
For finite rank take $\sin(j\langle x,e_0\rangle)$ with $e_0$ a unit vector in $\ker Q$.

We can construct limits without appealing to compactness by reversing the usual order of things. We prescribe the interface and the incoming slope, and seek boundary values, independent of $\varepsilon$, which give rise to this configuration.

For this construction $Q$ may again have a kernel. Fix a unit eigenvector $e$ with $Qe=qe$, $q>0$. Write $x=te+z$, $z\in H_e=e^\perp$, and $A=Q|_{H_e}$. Put $s^\pm=\max\{\pm s,0\}$ and $P_{a,b}(s)=as^+-bs^-$. We say that $W$ has intrinsic slopes $a,b>0$ at a zero $x$ if, for some unit $n_x\in H_0$,
\begin{equation}\label{in:expansion}
 W(x+Q^{1/2}h)=P_{a,b}(\langle n_x,h\rangle)+o(\|h\|).
\end{equation}

Let $\beta$ be Lipschitz and $g,b$ real analytic near $0\in H_e$, with $g(0)=0$, $b(0)>0$.

\begin{theorem}[Prescribed free boundary]\label{rc:signed}
Locally, $\Gamma=\{t=g(z)\}$ is the free boundary of a function $W$, $Q$-harmonic in both phases, with prescribed incoming slope $b(z)$ and outgoing slope $a(z)$ satisfying
$$
 a(z)^2-b(z)^2=2\alpha M .
$$
If $\Tr A>0$, there is a bounded domain $D$ about zero on which \eqref{in:equation} with boundary values $W$ has a unique solution $u_\varepsilon\in\mathrm{BUC}(\overline D)$ for all small $\varepsilon$ and $\|u_\varepsilon-W\|_\infty\le C\varepsilon$.
\end{theorem}

In the proof we follow the level surfaces through the reaction layer. Their heights change by $O(\varepsilon)$, while the slopes undergo a change of order one. The quantity estimated in Theorem~\ref{gr:trace} allows us to keep track of both. We shall have the freedom to stretch the coordinates in directions of small diffusion before imposing analyticity on the data. This allows for quite irregular interfaces in the original norm.

\subsection{Flatness and regularity}
In the finite-dimensional theory, initiated by Alt and Caffarelli \cite{AC} and Alt, Caffarelli and Friedman \cite{ACF}, one often seeks a sequence $r_j\downarrow0$ along which $u(x+r_jy)/r_j$ converges uniformly on compact sets to a two-plane $P_{a,b}(\langle y,\nu\rangle)$, $\|\nu\|=1$. For $j$ large we then have as good an approximation as desired on the unit ball. This is the starting point of the improvement of flatness argument \cite{Caf,CafII,DPSV}.

In infinite dimensions convergence on compact sets gives no such control on the unit ball. Suppose, nevertheless, that the free boundary can be approximated by hyperplanes on entire balls of decreasing radii. We would still have to extract a converging sequence of unit normals. Both difficulties occur for solutions of \eqref{in:equation} in the limit as $\varepsilon\downarrow0$.

Fix an injective $Q$ on an infinite-dimensional $H$, a Lipschitz profile $\beta$ and a constant intrinsic incoming slope $b>0$. In both results below $u$ is a uniform limit of solutions of \eqref{in:equation} with fixed sign-changing boundary values. The common free boundary
$$
 \Sigma=\partial_D\{u>0\}\cap\partial_D\{u<0\}
$$
is a graph $t=g(z)$ through zero, where $\partial_D$ denotes relative boundary in $D$. At each point of $\Sigma$, \eqref{in:expansion} holds with quadratic error and $a^2-b^2=2\alpha M$. A tangent hyperplane at $x$ in the Hilbert norm means a fixed hyperplane $\Pi$ through $x$ for which $\sup_{y\in\Sigma\cap B_r(x)}\dist(y,\Pi)=o(r)$. Here and below, almost every point of $\Sigma$ is understood with respect to Gaussian perimeter, for which we give a graph area formula in Section~\ref{ro:section}.

\begin{theorem}[Two-plane blow-ups without flatness]\label{ro:rough}
There is a Lipschitz limit $u$ such that, at every $x\in\Sigma$, $u(x+r\,\cdot)/r$ converges to a two-plane uniformly on compact sets as $r\downarrow0$. The graph $\Sigma$ can have arbitrarily small Lipschitz constant, yet at almost every $x\in\Sigma$,
$$
 \inf_\Pi\sup_{y\in\Sigma\cap B_r(x)}\dist(y,\Pi)\ge c(x)r
$$
for all small $r$, where $c(x)>0$ and $\Pi$ ranges over affine hyperplanes.
\end{theorem}

In particular, no relatively open portion of $\Sigma$ is of class $C^1$. Nevertheless, up to a set of perimeter zero, this graph is covered by countably many smooth graphs (Corollary~\ref{ro:smooth}). The distinction between directional and Fr\'echet differentiability of Lipschitz functions \cite{Preiss82,Preiss90,BPT} thus persists even under the Bernoulli condition.

In the next result a Lipschitz graph is taken over an open subset of a proper closed subspace, with values in its orthogonal complement. We use the Hilbert norm. Fix an increasing concave modulus of continuity $\omega$ with $\omega(0)=0$ and $\omega(r)/r\to\infty$ as $r\downarrow0$.

\begin{theorem}[Flatness without a tangent plane]\label{ro:sine}
One can choose $u$ and $g$ with modulus $C\omega$ so that $\Sigma$ meets every Lipschitz graph in a set of perimeter zero, regardless of its orientation. Yet at almost every $x\in\Sigma$ there are hyperplanes $\Pi_{x,r}$ through $x$ with
\begin{equation}\label{ro:bilateral}
 \sup_{y\in\Sigma\cap B_r(x)}\dist(y,\Pi_{x,r})
 +\sup_{y\in\Pi_{x,r}\cap B_r(x)}\dist(y,\Sigma)=o(r).
\end{equation}
At \emph{every} $x\in\Sigma$, the unit normals of any sequence of affine hyperplanes for which the first supremum is $o(r)$ along radii tending to zero converge weakly to zero. In particular, $\Sigma$ has no tangent hyperplane at any point in the Hilbert norm.
\end{theorem}

Related phenomena arise in the theory of Gaussian perimeter. In their analogue of De Giorgi's blow-up theorem, Ambrosio, Figalli and Runa \cite[Theorem~1.1]{AFR} show that, under suitable rescalings, sets of finite Gaussian perimeter approach half-spaces in Gaussian volume, on average with respect to perimeter. For the minimization problem itself, Goldman and Novaga \cite[Proposition~3.5]{GN} prove that half-spaces are the only local minimizers of Gaussian perimeter with prescribed volume.

For the two solutions above, the blow-ups at every free boundary point converge to a two-plane profile in $L^p$ of the Gaussian measure for every $1\le p<\infty$. In Theorem~\ref{ro:sine} no subsequence converges uniformly on compact sets. As we shall see in Section~\ref{ro:gauss}, the linear functional defining the limiting profile need not be continuous in the Hilbert norm.

\section{Proof of the uniform Lipschitz estimate}\label{gr:sec}

We give a slightly more precise form of Theorem~\ref{gr:trace}. Let $u\in\mathrm{BUC}(B_{2R}(a))$ solve $L_Qu=f(u)$ with $f$ continuous and nonnegative on $I=[m,l]$, the closure of the range of $u$. Write
$$
 B(s)=\int_m^s f(v)\,dv,\qquad U=l-m,\qquad k=\frac{\pi\sqrt{\Tr Q}}{2R}.
$$
We shall prove
\begin{equation}\label{gr:pointwise}
 \|D_Qu(x)\|^2\le 2B(u(x))+25k^2U^2,\qquad x\in B_R(a).
\end{equation}
For $f=f_\varepsilon$ we have $B(u)\le\alpha M$. Integration along segments in $B_R(a)$ now gives \eqref{in:grad}. The case $f=0$ will also be useful in Section~\ref{rc:sec}.

We first establish differentiability, allowing bounds to depend on $\max f$. We then remove this dependence. Only the second step uses the fact that the right-hand side is a function of $u$.

\subsection{Approximation on finite-dimensional sections}
Let $E_n$ be the span of the first $n$ eigenvectors with positive eigenvalues, taking $E_n=H_0$ once they are exhausted. Write $P_n$ for the orthogonal projection onto $E_n$ and $Q_n$ for the restriction of $Q$ to $E_n$. A section is a translate of $E_n$. We denote by $\omega_v$ a modulus of uniform continuity of $v$.

We shall repeatedly use the smooth variational principle of Borwein and Preiss \cite{BP}. On a closed bounded set an upper semicontinuous function bounded from above attains its maximum after subtraction of a perturbation arbitrarily small there in $C^2$. Indeed one can use a weighted sum of squared distances with arbitrarily small total weight.

\begin{lemma}\label{gr:envelope}
Let $v,F_0\in\mathrm{BUC}(G)$ on a bounded open set $G$, with $L_Qv\ge F_0$. On the parts of the sections a fixed positive distance inside $G$ there are continuous functions $w_n^+$ such that
$$
 0\le w_n^+-v\le a_n,\qquad L_{Q_n}w_n^+\ge F_0-b_n,
$$
where $a_n,b_n\to0$ uniformly in the section. For $L_Qv\le F_0$ one has $0\le v-w_n^-\le a_n$ and $L_{Q_n}w_n^-\le F_0+b_n$.
\end{lemma}

\begin{proof}
Fix $d>0$ and consider points at distance at least $d$ from $H\setminus G$. Choose $0<r<d/2$ and $\delta_n\downarrow0$ so that $\Tr(Q(I-P_n))/\delta_n\to0$. As in \cite{CKS,ST}, set
$$
 w_n^+(z)=\sup_{\substack{y\perp E_n\\\|y\|\le r}}
 \left\{v(z+y)-\frac{\|y\|^2}{2\delta_n}\right\}.
$$
Comparison with $y=0$ restricts the supremum to $\|y\|\le C\sqrt{\delta_n}$. Thus $a_n=\omega_v(C\sqrt{\delta_n})$ suffices, and $w_n^+$ inherits the modulus of $v$.

Let $\phi$ touch $w_n^+$ strictly from above at $z_*$. On the product of a small closed section ball about $z_*$ and the transverse ball $\|y\|\le r$, maximize
$$
 v(z+y)-\phi(z)-\|y\|^2/(2\delta_n)
$$
up to a smooth perturbation as above. As the perturbation vanishes, $z\to z_*$ by compactness of the section ball and strict contact. For $n$ large, $y$ stays in the interior. The transverse quadratic contributes exactly $\Tr(Q(I-P_n))/\delta_n$ to the trace. We obtain
$$
 L_{Q_n}\phi(z_*)\ge F_0(z_*)-\omega_{F_0}(C\sqrt{\delta_n})-\Tr(Q(I-P_n))/\delta_n .
$$
Apply the same argument to $-v$ for the other inequality.
\end{proof}

\subsection{Existence of the gradient}
\begin{lemma}\label{gr:heat}
If $L_Qv=F_0$ in $B_{2R}(a)$ with $v,F_0\in\mathrm{BUC}(B_{2R}(a))$, then $p=D_Qv$ exists everywhere. On smaller concentric balls it is bounded, uniformly continuous in the Hilbert norm, and $\sup\|(I-P_n)p\|\to0$.
\end{lemma}

\begin{proof}
On a section ball centered at $x$ a fixed distance inside $B_{2R}(a)$ solve
$$
 w_{n,t}-L_{Q_n}w_n=-F_0,\qquad 0<t\le2,
$$
with initial and lateral values $v$. Parabolic comparison absorbs the errors of Lemma~\ref{gr:envelope} independently of the least eigenvalue of $Q_n$. Indeed,
$$
 w_n^+-a_n-tb_n\le w_n\le w_n^-+a_n+tb_n .
$$
In particular $\|w_n-v\|_\infty\le\delta_n:=a_n+2b_n$.

\smallskip\noindent
\emph{An interior estimate.}
In the coordinates $z=x+Q_n^{1/2}y$ the operator becomes $\Delta_y$. For a bounded solution of $w_t-\Delta_yw=G$ with bounded continuous $G$, we claim that in smaller cylinders away from the initial time,
\begin{equation}\label{gr:heatmod}
 \begin{aligned}
 |D_yw|&\le C,\\
 |D_yw(y+h,t)-D_yw(y,t)|&\le C|h|(1+|\log |h||),\quad 0<|h|<1/2 .
 \end{aligned}
\end{equation}
Here the spatial margins are measured in $z$. Besides these margins and the time interval, $C$ depends only on $\Tr Q$ and the bounds for $w,G$.

Fix $n$ and first take smooth data. Extend $G$ by zero in space and write $w=J+H$, where
$$
 J(y,t)=\int_0^t T_sG(\cdot,t-s)(y)\,ds
$$
and $T_s$ denotes convolution with the Euclidean heat kernel. Its first and mixed second derivatives in unit directions have $L^1$ norms at most $Cs^{-1/2}$ and $Cs^{-1}$, independently of $n$. Indeed, after rotation only the first two factors of the product kernel need be differentiated. The gradient of $J$ is thus bounded, and its increment under a translation by $h$ is bounded by
$$
 C\int_0^{|h|^2}s^{-1/2}\,ds+C|h|\int_{|h|^2}^2s^{-1}\,ds
 \le C'|h|(1+|\log |h||).
$$

The remainder $H=w-J$ is caloric in the interior. Take $\eta=\chi^2$ with $\chi$ a smooth cutoff in $(z,t)$, vanishing near the parabolic boundary and equal to one on an intermediate cylinder. For $L=\Delta_y-\partial_t$,
$$
 L(\eta|D_yH|^2+C_0H^2)
 \ge (L\eta-2|D_y\eta|^2/\eta+2C_0)|D_yH|^2
 \qquad(\eta>0).
$$
This follows by completing the square in the Hessian. Since $|\Delta_y\chi|\le\Tr Q\,\|D_z^2\chi\|$ and $|D_y\chi|\le\|Q^{1/2}\|\|D_z\,\chi\|$, a choice of $C_0$ independent of $n$ makes the right-hand side nonnegative. The maximum principle bounds $|D_yH|$ by $C\|H\|_\infty$. Applying the same estimate to each unit directional derivative on a smaller cylinder bounds the operator norm of $D_y^2H$. This proves \eqref{gr:heatmod}.

On a smaller closed cylinder approximate the data uniformly by smooth functions. Comparison gives uniform convergence of the solutions. Their gradients converge in the interior since, by \eqref{gr:heatmod}, a difference quotient of step $s$ in any unit direction differs from the derivative by at most $Cs(1+|\log s|)$.

\smallskip\noindent
\emph{Passage to the derivative.}
Let $p_n(x)$ be the $y$-gradient of $w_n$ at the center at time one, viewed in $H_0$. For small $s>0$, integration along the segment from $0$ to $sP_nh$ gives
\begin{equation}\label{gr:taylor}
 \begin{aligned}
 &\sup_{\|h\|\le1}\left|\frac{v(x+sQ^{1/2}h)-v(x)}s-\langle p_n(x),h\rangle\right|\\
 &\hspace{12mm}\le Cs(1+|\log s|)+\frac{2\delta_n+\omega_v(s\|Q^{1/2}(I-P_n)\|)}s .
 \end{aligned}
\end{equation}
Fix $s>0$. By compactness of $Q^{1/2}$ \cite[Chapter~7]{Botelho}, the fraction on the right tends to zero. Comparing two indices in \eqref{gr:taylor}, we obtain
$$
 \limsup_{n,j\to\infty}\sup_x\|p_n(x)-p_j(x)\|\le2Cs(1+|\log s|).
$$
Letting $s\downarrow0$ proves uniform convergence. By \eqref{gr:taylor} the limit is $D_Qv$, with uniformly small tails since $p_n\in E_n$. It is uniformly continuous since, for fixed $s$, the difference quotients are equicontinuous in $x$ for $\|h\|\le1$.

We record a consequence for later use. For any other approximations on the sections with uniform bounds \eqref{gr:heatmod} and errors in value $\delta_n\to0$, the gradients converge uniformly to $D_Qv$ on smaller cylinders. Indeed, compare \eqref{gr:taylor} at each interior point and time with its limiting form, first letting $n\to\infty$ and then $s\downarrow0$.
\end{proof}

\subsection{A local form of Modica's estimate}
\begin{proof}[Proof of Theorem~\ref{gr:trace}]
Fix $x_0\in B_R(a)$. On $\overline B_R(x_0)$ put
$$
 \eta(x)=\cos^2\!\left(\frac{\pi\|x-x_0\|}{2R}\right),\quad
 P=\|D_Qu\|^2-2B(u),\quad N^2=\sup\eta P^+ .
$$
The cutoff is smooth at the center. In the coordinates $y$ of any section,
$$
 |D_y\eta|^2\le4k^2\eta(1-\eta),\qquad \Delta_y\eta\ge-2k^2 .
$$
Indeed, with $t=\pi\|x-x_0\|/R$, the radial and tangential eigenvalues of $D^2\eta$ are $-\pi^2/(2R^2)$ times $\cos t$ and $\sin t/t$, respectively. We claim that
\begin{equation}\label{gr:primitive}
 \eta P\le A(u),\qquad
 A(s)=4kN(s-m)+5k^2\big(U^2-(l-s)^2\big).
\end{equation}
This gives $N^2\le4kNU+5k^2U^2$, whence $N\le5kU$. Since $\eta(x_0)=1$, we obtain \eqref{gr:pointwise}.

\smallskip\noindent
\emph{The choice of the quadratic.}
First consider a smooth solution $v$ of $Lv=f_n(v)$, $L=\Delta_y-\partial_t$, where $f_n$ is a smooth approximation of $f$ and $B_n'=f_n$. Let $E=|D_yv|$, $\mathcal P=E^2-2B_n(v)$ and, where $E>0$, $e=D_yv/E$. Direct differentiation gives
$$
 L\mathcal P=2\sum_{i,j}v_{y_i y_j}^2-2f_n(v)^2,\qquad
 D_y^2v\,e=f_n(v)e+\frac{D_y\mathcal P}{2E}.
$$
Keeping only the column of the Hessian in direction $e$ yields
$$
 \mathcal L\mathcal P\ge\frac{|D_y\mathcal P|^2}{2E^2},
 \qquad \mathcal L=L-\frac{2f_n(v)}E\,\partial_e .
$$
Since $\mathcal L v=-f_n(v)$, completing the square in $D_y\mathcal P$ gives, for $W=\eta\mathcal P-A(v)$ and $\eta>0$,
\begin{equation}\label{gr:localized-drift}
 \begin{aligned}
 \mathcal L W\ge{}&
 f_n(v)\left(A'(v)-\frac{2\mathcal P}E\,\partial_e\eta\right)\\
 &{}+\mathcal P\Delta_y\eta-A''(v)E^2-\frac{2E^2|D_y\eta|^2}{\eta}.
 \end{aligned}
\end{equation}
Where $P>0$, we have $\sqrt\eta\,P/\|D_Qu\|\le\sqrt{\eta P}\le N$. Thus $A'\ge4kN$ on $I$ will absorb the reaction. To see the role of the second derivative, suppose $0<\mathcal P\le E^2$. Since $-A''=10k^2$, the second line of \eqref{gr:localized-drift} is bounded below by
$$
 \big(10-2-8(1-\eta)\big)k^2E^2=8k^2\eta E^2 .
$$
We shall use these inequalities at the limiting point of contact.

\smallskip\noindent
\emph{Approximation at the contact point.}
Suppose $d=\sup(\eta P-A(u))>0$. For $0<\delta<d/4$ take a smooth $\rho$ with $C^2$ norm at most $\delta$ on the ball such that $\eta P-A(u)-\rho$ attains its maximum at $x_*$ \cite{BP}. By Lemma~\ref{gr:heat} the function we perturb is continuous and bounded. Since $A\ge0$ on $I$, $x_*$ is interior. Writing $E_*=\|D_Qu(x_*)\|$, we have
$$
 \eta(x_*)E_*^2\ge\eta(x_*)P(x_*)\ge d/2 .
$$
In particular, for some unit $\zeta\in\bigcup_n E_n$ and $b=Q^{1/2}\zeta$,
$$
 \partial_bu=\langle D_Qu,\zeta\rangle\ge\lambda>0
$$
on a neighborhood of $x_*$. This is the only place where we have to approximate the nonlinear equation.

Extend $f$ constantly past the endpoints of $I$, take nonnegative smooth mollifications $f_n$ and normalize $B_n(m)=0$. On sections $x_*+E_n$ containing the direction $b$, the approximations of Lemma~\ref{gr:envelope} satisfy
$$
 L_{Q_n}w_n^+\ge f_n(w_n^+)-r_n,\qquad
 L_{Q_n}w_n^-\le f_n(w_n^-)+r_n,
$$
where $r_n=b_n+\omega_f(a_n)+\|f_n-f\|_\infty\to0$. Taking the transverse radius sufficiently small, both inherit the lower bound $\lambda$ in first differences along $b$, since the same translations enter their definition.

On a smaller section ball solve
$$
 v_{n,t}=L_{Q_n}v_n-f_n(v_n),\qquad 0<t\le2,
$$
with initial and lateral values $u$. These finite-dimensional problems have smooth interior solutions since $f_n$ is smooth, bounded and globally Lipschitz. We need convergence independently of $\mathrm{Lip}(f_n)$. Slide the two approximations by $h_n(t)=(a_n+tr_n)/\lambda$. We claim that
$$
 w_n^+(z-h_n(t)b)\le v_n(z,t)\le w_n^-(z+h_n(t)b).
$$
On the parabolic boundary the first translate is at most $w_n^+(z)-\lambda h_n(t)\le u(z)$. If $\phi$ touches it from above at $(z,t)$, follow the path $\tau\mapsto(z+(h_n(\tau)-h_n(t))b,\tau)$ along which the translate is constant. Thus $\phi_t+h_n'\partial_b\phi=0$. Positive increments along $b$ give $\partial_b\phi\ge\lambda$, so $\phi_t\le-r_n$ absorbs the elliptic error. At a lower contact with the other translate, negative increments along $b$ give $\partial_b\phi\ge\lambda$ and hence $\phi_t=h_n'\partial_b\phi\ge r_n$.

For each $n$ we may use parabolic comparison with an exponential weight of rate greater than $\mathrm{Lip}(f_n)$. The translates give
$$
 \|v_n-u\|_\infty\le\omega_u(\|b\|h_n(2))\longrightarrow0 .
$$
Since $|f_n(v_n)|\le\max_I f$, the bounds in \eqref{gr:heatmod} are uniform in $n$. Lemma~\ref{gr:heat} therefore gives $D_yv_n\to D_Qu$ uniformly on smaller cylinders.

\smallskip\noindent
\emph{Conclusion.}
On a closed interior cylinder about $(x_*,1)$ maximize $W_n-\ell$, with $W_n$ the above $W$ for $v_n$ and
$$
 \ell(z,t)=\rho(z)+\delta\|z-x_*\|^2+(t-1)^2 .
$$
At a maximum $(z_n,t_n)$, comparison with $(x_*,1)$ gives
$$
 \delta\|z_n-x_*\|^2+(t_n-1)^2
 \le 2\|W_n-(\eta P-A(u))\|_\infty\longrightarrow0 .
$$
Thus the maxima are eventually interior. There $E\to E_*$, $\mathcal P\to P(x_*)\in(0,E_*^2]$, and
$$
 \limsup_n\left|\frac{2\mathcal P}E\,\partial_e\eta\right|
 \le4k\sqrt{\eta(x_*)}\,\frac{P(x_*)}{E_*}\le4kN .
$$
The reaction term in \eqref{gr:localized-drift} thus has nonnegative lower limit. The estimate for the second line gives
$$
 4k^2d\le8k^2\eta(x_*)E_*^2\le\liminf_n\mathcal L W_n
 \le\limsup_n\mathcal L\ell\le C\delta .
$$
Indeed $|\Delta_y\rho|\le\delta\Tr Q$, $|D_y\rho|\le\delta\|Q^{1/2}\|$ and $E_*\ge\sqrt{d/2}$, so $C$ is independent of $\delta$. Letting $\delta\downarrow0$ proves \eqref{gr:primitive}, and hence the theorem.
\end{proof}

\subsection{Sharpness}\label{gr:sharp}
We refine the radial example of \cite[Section~7]{NST}. Fix orthonormal eigenvectors $e_1,e_2$ with eigenvalues $q_1,q_2>0$ and put $y_i=\langle x,e_i\rangle/\sqrt{q_i}$. Throughout the construction we use a single smooth profile $\beta$ positive precisely on $(l,b)$, $-1<l<0<b<1$. For $0<\delta<-l$ let
$$
 (r\varphi_\delta')'=r\beta(\varphi_\delta),\qquad
 \varphi_\delta(0)=l+\delta,\quad\varphi_\delta'(0)=0 .
$$
Integrating twice gives a contraction \cite{Botelho} on $C([0,L])$ for $L^2\|\beta'\|_\infty<4$. The integral equation gives $\varphi_\delta''(0)=\beta(l+\delta)/2$. Since $0\le\varphi_\delta'\le r\|\beta\|_\infty/2$, the solution continues globally. Moreover $r\varphi_\delta'$ is positive and nondecreasing for $r>0$. Thus $\varphi_\delta$ reaches $b$ at a finite $r_\delta$ and is logarithmic thereafter. By continuous dependence, $\varphi_\delta\to l$ as $\delta\downarrow0$ in $C^1$ on bounded intervals, so $r_\delta\to\infty$.

Multiplying by $\varphi_\delta'/r$ gives $|\varphi_\delta'|\le\sqrt{2M}$ and
$$
 \frac{\varphi_\delta'(r_\delta)^2}{2}
 =\int_{l+\delta}^b\beta(s)\,ds
   -\int_0^{r_\delta}\frac{\varphi_\delta'(r)^2}{r}\,dr .
$$
The loss in the last integral tends to zero. On $[0,L]$ this follows by dominated convergence, and the tail is bounded by $\sqrt{2M}(b-l)/L$. Thus $\varphi_\delta'(r_\delta)\to\sqrt{2M}$.

Put $\varepsilon_\delta=r_\delta^{-2}$. Then $u_\delta(x)=\varepsilon_\delta\varphi_\delta(\sqrt\alpha\,|y|/\varepsilon_\delta)$ solves \eqref{in:equation} with $\varepsilon=\varepsilon_\delta$, also at $y=0$. For $r\ge r_\delta$ we have
$$
 \varphi_\delta(r)=b+r_\delta\varphi_\delta'(r_\delta)\log(r/r_\delta).
$$
Consequently $\|u_\delta\|_{L^\infty(B_2)}\le C(1+\log r_\delta)/r_\delta\to0$. At $x_\delta=\sqrt{q_1}\,e_1/(\sqrt\alpha\,r_\delta)$ the value is $\varepsilon_\delta b>0$, whereas $u_\delta(0)<0$. Since $x_\delta\to0$,
$$
 [u_\delta]_{\mathrm{Lip}_Q(B_1)}^2
 \ge\|D_Qu_\delta(x_\delta)\|^2
 =\alpha\varphi_\delta'(r_\delta)^2\longrightarrow 2\alpha M .
$$
The reverse bound in the limit follows from \eqref{in:grad}.

In rank one, Lemma~\ref{gr:envelope} and stability give convexity along $e_1$ since $f_\varepsilon\ge0$. The secants of length $R$ on either side yield $[u_\varepsilon]_{\mathrm{Lip}_Q(B_R)}\le\sqrt{q_1}\operatorname{osc}_{B_{2R}}u_\varepsilon/R$.

To see the role of the trace, write $x_i=\langle x,e_i\rangle$ and, for $n\ge2$, put $S=\sum_{i=2}^n q_i$. The function
$$
 v(x)=\sin\left(\sqrt{S/q_1}\,\frac{x_1}{2R}\right)
       \prod_{i=2}^n\cosh\left(\frac{x_i}{2R}\right)
$$
is $Q$-harmonic, with $4R^2\|D_Qv(0)\|^2=S$. Since $\cosh t\le e^{t^2/2}$, $|v|\le\sqrt e$ on $B_{2R}$. Hence the ratio $R^2\|D_Qv(0)\|^2/(\operatorname{osc}_{B_{2R}}v)^2$ is at least $S/(16e)$. The linear function $x_1$ gives $q_1/16$. Taking the larger bound and exhausting the positive eigendirections gives a lower bound of $\Tr Q/(16(1+e))$ for the supremum of this ratio. In rank one the linear function suffices. This shows that the factor $\Tr Q$ in \eqref{gr:pointwise} has the correct order.

\section{The Dirichlet problem on a fixed domain}\label{ex:section}

We first treat arbitrary boundary data. For the free boundary problem of Theorem~\ref{rc:signed} we shall use the order of the values along a single direction to dispense with the spectral restriction.

\subsection{The increasing case}
Throughout, $D$ is bounded and open, $\tau=\Tr Q>0$, and we work in $\mathrm{BUC}(\overline D)$. Consider
\begin{equation}\label{di:res}
 a(v)-L_Qv=F(x),\qquad v|_{\partial D}=g,
\end{equation}
with $F\in\mathrm{BUC}(\overline D)$, $g\in\mathrm{BUC}(\partial D)$ and $a$ continuous, satisfying $a(t)-a(s)\ge\mu(t-s)$ for $t\ge s$, $\mu>0$.

\begin{lemma}\label{di:proper}
Comparison holds for \eqref{di:res}. A solution exists if, for every $\eta>0$, there are a subsolution $\ell_\eta$ and a supersolution $r_\eta$ with
$$
 g-\eta\le\ell_\eta\le g\le r_\eta\le g+\eta
 \quad\text{on }\partial D .
$$
\end{lemma}

\begin{proof}
Let $v,w$ be a subsolution and a supersolution ordered on $\partial D$. If $v(x_0)-w(x_0)>2\eta>0$, uniform continuity keeps $\{v-w>\eta\}$ a positive distance from $\partial D$. On its section through $x_0$ parallel to $E_n$, Lemma~\ref{gr:envelope} gives uniform approximations satisfying
$$
 a(v_n^+)-L_{Q_n}v_n^+\le F+o(1),\qquad
 a(w_n^-)-L_{Q_n}w_n^-\ge F-o(1).
$$
On the relative boundary $v_n^+-w_n^-\le\eta+o(1)$. Adding $3\eta/2$ to $w_n^-$ absorbs both errors for large $n$. Finite-dimensional comparison \cite[Theorem~3.3]{CIL} now contradicts the gap at $x_0$.

Let $v$ be the supremum of the subsolutions with trace at most $g$. By comparison, $\ell_\eta\le v\le r_\eta$. We prove uniform continuity of $v$ without assuming a common modulus for the subsolutions.

Fix $\eta>0$. Choose $\|h\|$ so small that the oscillation of either barrier between points at distance at most $4\|h\|$ is at most $\eta$, and $\omega_F(\|h\|)\le4\mu\eta$. If $x,x+h\in D$ and $\dist(x,\partial D)\le2\|h\|$, choose $y\in\partial D$ within $3\|h\|$ of $x$. Then
$$
 r_\eta(x+h)\le g(y)+2\eta\le\ell_\eta(x)+4\eta .
$$
For any subsolution $w$ in the family, $w(\cdot+h)-4\eta$ is a subsolution wherever defined in $D$, since the decrease in $a$ is at least $4\mu\eta$. Take its maximum with $\ell_\eta$ where $\dist(\cdot,\partial D)>\|h\|$ and keep $\ell_\eta$ elsewhere. The two definitions agree on a strip, so the result belongs to the family. Taking suprema and reversing $h$ gives $|v(x+h)-v(x)|\le4\eta$. The barriers give the trace.

For completeness, if $\phi$ touches $v$ from above at $x$, choose members $v_j$ with $v_j(x)\to v(x)$. Maximize $v_j-\phi-\|\cdot-x\|^4$ on a small closed ball about $x$ after subtracting perturbations tending to zero in $C^2$ as in \cite{BP}. The contact points tend to $x$ and the values to $v(x)$, giving the subsolution inequality. This applies to any continuous supremum of subsolutions. If a lower test violates the supersolution inequality, subtract $\|\cdot-x\|^4$ and raise the test slightly. On a small ball this gives a strict subsolution with bounded derivative, below $v$ on the outer annulus and above it at $x$. Its maximum with $v$, extended by $v$, contradicts maximality.
\end{proof}

\subsection{Comparison for arbitrary data}
We say that $D$ has \emph{uniform support} if at each $y\in\partial D$ there is a supporting hyperplane with outward unit normal $n_y$ such that the distances $s_y(x)=\langle n_y,y-x\rangle$ satisfy
$$
 \inf_{\substack{y\in\partial D,\ x\in\overline D\\ \|x-y\|\ge r}}
 s_y(x)>0 \qquad(r>0).
$$
For a ball of radius $R$ the infimum is at least $r^2/(2R)$.

Suppose $D\subset B_R(0)$ and $b\in\mathrm{BUC}(\mathbb R)$ satisfies \eqref{in:down}. To compensate for the possible decrease of $b$ we use a weight $h\in C^2(D)\cap\mathrm{BUC}(\overline D)$ with
$$
 \inf_D h>0,\qquad -L_Qh\ge\kappa h,\qquad \kappa>K .
$$

\begin{proposition}\label{ex:dirichlet}
Such a weight gives comparison for $L_Qu=b(u)$ and, on domains with uniform support, unique solvability for all boundary values. A weight exists if $KR^2<2\tau$ or $2R\sqrt K<\Tr\sqrt Q$.
\end{proposition}

\begin{proof}
Take $a(s)=(\mu+K)s+b(s)$ in \eqref{di:res}, $\mu>0$. For a subsolution $v$ and supersolution $w$ of the original equation ordered on the boundary, suppose $t=\sup_D(v-w)/h>0$. With $s=t(\mu+K)/(\mu+\kappa)$,
$$
 a(w+sh)-L_Q(w+sh)\ge(\mu+K)w+(\mu+\kappa)sh\ge(\mu+K)v.
$$
Lemma~\ref{di:proper} gives $v\le w+sh$, contradicting $s<t$.

To solve \eqref{di:res} for any $F$, set
$$
 B_y(x)=\eta+L_\eta s_y(x)-k\|x-y\|^2,\qquad
 2k\tau\ge \|F\|_\infty+\max_{|s|\le\|g\|_\infty}|a(s)|.
$$
Choosing $r$ with $kr^2+\omega_g(r)\le\eta$ and using uniform support beyond $r$, we find a common $L_\eta$ making $B_y\ge0$ on $\overline D$ and $B_y(x)\ge|g(x)-g(y)|$ on $\partial D$. Since $L_QB_y=-2k\tau$, the supremum of $g(y)-B_y$ and infimum of $g(y)+B_y$ over $\partial D$ are Lipschitz barriers. Denote the solution by $S(F)$. Comparison after shifting by a multiple of $h$ gives
$$
 \|S(F_1)-S(F_2)\|_h\le\frac{\|F_1-F_2\|_h}{\mu+\kappa},
 \qquad \|v\|_h=\sup_D|v|/h .
$$
Thus $v\mapsto S((\mu+K)v)$ is a strict contraction in an equivalent norm. Its fixed point \cite{Botelho} solves the problem.

For the first sufficient condition take $h=R^2+\delta-\|x\|^2$ with $\delta>0$ small. For the second choose finitely many positive eigenvalues with $S=\sum_i\sqrt{q_i}>2R\sqrt K$. Set $Be_i=q_i^{-1/2}e_i$ on their eigenvectors and $B=0$ on the orthogonal complement. For $h=\exp(-a_0\langle Bx,x\rangle)$ and $a_0=S/(4R^2)$, we have $\|Q^{1/2}Bx\|\le R$ and
$$
 L_Qh/h=-2a_0S+4a_0^2\|Q^{1/2}Bx\|^2\le-S^2/(4R^2).
$$
\end{proof}

The solution is the least supersolution, i.e., it lies below every supersolution with trace at least $g$. In particular, if $\Tr\sqrt Q=\infty$, for Lipschitz $\beta$ we may solve \eqref{in:equation} on the same ball for every $\varepsilon>0$. Comparison with constants gives
$$
 \min\{-\varepsilon,\inf_{\partial D}g\}\le u_\varepsilon\le\sup_{\partial D}g .
$$

On a finite-dimensional ball with positive definite diffusion, existence alone requires no restriction on $K$. Indeed, for $b$ bounded and Lipschitz, iterate $(\mu-L_Q)u_{j+1}=\mu u_j-b(u_j)$ on $B_R$ with trace $g$ and $\mu>\mathrm{Lip}(b)$. Start at the lower of the barriers $\pm(\|g\|_\infty+A(R^2-\|x\|^2))$, $2A\tau\ge\|b\|_\infty$. Comparison gives increasing iterates between them. The sources are uniformly bounded, so the common boundary barriers above and the interior estimate of Lemma~\ref{gr:heat} give equicontinuity, since $Q$ is positive definite. Compactness \cite{Botelho} and monotonicity yield uniform convergence to a solution, by comparison with constant shifts in \eqref{di:res}. Uniform approximation of $b\in\mathrm{BUC}(\mathbb R)$ by bounded Lipschitz functions, with the same supremum bound, gives existence in this case as well by the same compactness argument and viscosity stability \cite{CIL}.

\subsection{The threshold for comparison}
The relation between the first eigenvalue and the maximum principle is classical \cite{BNV,BCPR}. Here comparison persists at equality, though the solution may depend discontinuously on the boundary values.

\begin{proof}[Proof of Theorem~\ref{sp:threshold}]
Let $Q$ be injective, $H$ infinite dimensional, and $D$ have uniform support. Translate so that $0\in D$. The support condition implies convexity, since a segment joining interior points cannot meet a supporting plane. Write $\lambda_n=\lambda_1(-L_{Q_n},P_nD)$, $\Lambda=\Lambda_Q(D)$. Applying the Rayleigh inequality to the sections of $P_{n+1}D$ at fixed last coordinate and integrating gives $\lambda_n\le\lambda_{n+1}$. The characterization by comparison will show independence of the eigenbasis.

On a ball, put $S_n=\sum_{i\le n}\sqrt{q_i}$. Integrating the divergence of $\varphi^2\sqrt{Q_n}\,x$ for $\varphi\in C_c^\infty(P_nB_R)$ gives
$$
 S_n\|\varphi\|_2^2\le2R\|\varphi\|_2\|Q_n^{1/2}D\varphi\|_2 .
$$
The inscribed box of half-lengths $R q_i^{1/4}/\sqrt{S_n}$ has first eigenvalue $\pi^2S_n^2/(4R^2)$, proving \eqref{sp:two}. Enclosing $D$ between balls shows that $\Lambda<\infty$ precisely when $\Tr\sqrt Q<\infty$.

If $K<\Lambda$, choose $n$ and $r>1$ with $\lambda_n/r^2>K$. The positive first eigenfunction on $rP_nD$, evaluated at $P_nx$, stays away from zero on $D$ and supplies the weight in Proposition~\ref{ex:dirichlet}.

\smallskip\noindent
\emph{Comparison at equality.}
Let $K=\Lambda<\infty$. In a ball, a section at nonzero height has smaller radius and hence larger first eigenvalue. We exploit this gain in a direction of arbitrarily small diffusion.

Suppose $v,w$ are a subsolution and a supersolution ordered on $\partial D$, yet $v-w$ has a positive lower bound on some $B_{2d}(x)\subset D$. With $y_j=\langle y,e_j\rangle$ set
$$
 D_j=\{y\in D:d/2<y_j<3d/2\}.
$$
Every weak limit $z$ of points $z^{(j)}\in D_j$, $j\to\infty$, lies in $\overline D$ by convexity \cite{Botelho}. For each $y\in\partial D$, $\|z^{(j)}-y\|\ge d/4$ eventually, since $y_j\to0$. The index from which this holds may depend on $y$, whereas the lower bound $s_y(z^{(j)})\ge c(d)>0$ furnished by uniform support does not. Passing to the weak limit gives $s_y(z)\ge c(d)$ for every $y$. Thus $B_{c(d)}(z)\subset D$, as any intervening boundary point would violate this bound. Choosing $\rho<1$ so close to one that $(\rho^{-1}-1)\sup_D\|y\|<c(d)$ gives $z\in\rho D$ for all such limits.

Choose $\rho<r'<r<1$ and then $n$ with $\lambda_n/r^2>K$. Now $P_nD_j\subset r'P_nD$ for all large $j$. Otherwise a weakly convergent subsequence of counterexamples \cite{Botelho} would project to a sequence converging in norm to a point of $\rho P_nD$. Let $h$ be the positive first eigenfunction on $rP_nD$ and choose $a>0$ with $\kappa=\lambda_n/r^2-a^2>K$. For $j>n$ large,
$$
 H_j(y)=C h(P_ny)
 \frac{\cosh(a(y_j-d)/\sqrt{q_j})}{\cosh(ad/(2\sqrt{q_j}))}
$$
satisfies $-L_QH_j=\kappa H_j$ on $D_j$. Since $h$ has positive minimum on $r'\overline{P_nD}$, a common $C$ gives $v-w\le H_j$ on $\partial D_j$. Since $b(w+H_j)\ge b(w)-KH_j$ and $\kappa>K$, $w+H_j$ is a supersolution. Using $H_j$ itself as weight in Proposition~\ref{ex:dirichlet} yields $v-w\le H_j$ throughout $D_j$. At $x+(d-x_j)e_j\in B_{2d}(x)$ the bound tends to zero, a contradiction.

\smallskip\noindent
\emph{Sharpness.}
For $k>\Lambda$ we construct a smooth nonzero $0\le\phi\le1$ supported a positive distance inside $D$ with
\begin{equation}\label{sp:bump}
 -L_Q\phi\le k\phi .
\end{equation}
Choose $0<r<1$ with $\Lambda/r^2<k$. By convexity, $r\overline D$ stays a positive distance inside $D$. In $rP_nD$ choose a smooth subdomain with first eigenvalue at most $\lambda_n/r^2+1/n$ by the Rayleigh quotient. Its positive first eigenfunction, normalized to have integral one, defines a measure $\sigma_n$ on $E_n\subset H$. A closed ball containing the supports is compact and metrizable in the weak topology \cite[Chapter~6]{Botelho}. By weak$^*$ compactness \cite[Chapter~6]{Botelho} and the Riesz representation theorem, a subsequence converges against weakly continuous functions to a measure $\sigma$ of mass one. Each projection onto $E_m$ is carried by $r\overline{P_mD}$. Hence $\sigma$ is carried by $r\overline D$, since points with all these projections are weak limits of points in $r\overline D$.

For nonnegative smooth $F$ of finitely many spectral coordinates, integration by parts gives, for large $n$,
$$
 \int -L_QF\,d\sigma_n\le(\lambda_n/r^2+1/n)\int F\,d\sigma_n
$$
since the exterior conormal derivative is nonpositive. Thus $\int -L_QF\,d\sigma\le k\int F\,d\sigma$. For a smooth nonnegative $F$ bounded together with its first two derivatives apply the inequality to $F_m=F\circ P_m$. Since
$$
 L_QF_m(y)=\sum_{i\le m}q_iD^2F(P_my)[e_i,e_i],
$$
the bound $q_i\|D^2F\|_\infty$ permits dominated convergence first in the series and then in the integral against $\sigma$. Thus the inequality holds for $F$ itself.

Take $F(y)=\chi(x-y)$ with $\chi$ a smooth nonnegative radial cutoff positive near zero and supported in a ball of radius less than $\dist(r\overline D,H\setminus D)$. Then $\phi(x)=\int\chi(x-y)\,d\sigma(y)$ gives \eqref{sp:bump} after normalization. Indeed, norm balls are weakly Borel and separability gives a ball of arbitrarily small radius with positive mass.

For $K>\Lambda$ take $k=K$ and $b(s)=K(1-|s|)^+$. The solution $1$ and the supersolution $1-\phi$ have identical traces, disproving comparison.

\smallskip\noindent
\emph{Discontinuity at equality.}
For the same reaction with $K=\Lambda<\infty$, the solution with trace $1$ is $1$. We show that for trace $1-\delta$, $0<\delta<1$, a solution exists and has negative infimum. Write $v=1-u$, $F(s)=(1-|1-s|)^+$. For $\mu>K$ define
$$
 (\mu-L_Q)T(v)=G(v):=\mu v+KF(v),\qquad T(v)|_{\partial D}=\delta .
$$
Lemma~\ref{di:proper} and the barriers above give an order preserving map of $[\delta,2]$ into itself. Also $G(cs)\le cG(s)$ for $s\ge0$, $c\ge1$. Take $0<c_0\le h\le1$ with $(\mu-L_Q)h=0$, a normalized exponential in the first coordinate. If $v\le cw$ in this interval, comparison gives
$$
 T(v)\le cT(w)-(c-1)\delta h
 \le [1+(c-1)(1-\delta c_0/2)]T(w).
$$
Thus the monotone iterates from $\delta$ and $2$ converge uniformly to the same limit, as their ratio tends uniformly to one. Comparison with constant shifts gives continuity of $T$, hence a fixed point $v$.

If $v\le1$, then $w=v-\delta/2\ge\delta/2$ satisfies $-L_Qw=Kv\ge K(1+\delta/2)w$. Use \eqref{sp:bump} with $K<k<K(1+\delta/2)$ and set $c=\sup_D\phi/w$. Comparing for $\mu-L_Q$ yields
$$
 \phi\le\frac{\mu+k}{\mu+K(1+\delta/2)}\,cw ,
$$
contrary to the definition of $c$. Thus $\inf_D u<0$.
\end{proof}

On a ball the criterion and the example of discontinuity extend to diffusions with a kernel. Use the positive eigendirections in the definition of $\Lambda$, stopping at the last one in finite rank. The construction of \eqref{sp:bump} is unchanged, with $\sigma$ carried by $H_0\cap r\overline B_R$. At equality, restrict the subsolution and the supersolution to $z+H_0$, $z\in\ker Q$, as justified below. For $0<\|z\|<R$ the threshold on this section is
$$
 \Lambda_Q(B_R)\,\frac{R^2}{R^2-\|z\|^2}>K .
$$
Comparison follows from the strict case and then by continuity at $z=0$. This last argument works even in the plane, for instance for $Q=\operatorname{diag}(1,0)$ on a disk.

\subsection{Loss of solvability on a ball}
\begin{proof}[Proof of Corollary~\ref{sp:fixed}]
The case $\Tr\sqrt Q=\infty$ follows from Proposition~\ref{ex:dirichlet}. Suppose $\Tr\sqrt Q<\infty$ and put $\Lambda=\Lambda_Q(B_R)$. For the time being, let $Q$ be injective. We first exhibit smooth sign-changing data for which $L_Qu=K(1-|u|)^+$ has no solution when $K>\Lambda$. We then keep the data fixed as $\varepsilon\downarrow0$.

\smallskip\noindent
\emph{The critical section.}
At height $d$ in direction $e_j$ the transverse radius is $\sqrt{R^2-d^2}$. Since $\Lambda_Q(B_r)=\Lambda R^2/r^2$, the limiting critical height is
$$
 d_0=R\sqrt{1-\Lambda/K}.
$$
Indeed, writing $Q^{(j)}=Q|_{e_j^\perp}$, for $j>n$ we have
$$
 \lambda_1(-L_{Q_n},P_nB_r)\le\Lambda_{Q^{(j)}}(B_r)\le\Lambda_Q(B_r)
$$
by the section argument for first eigenvalues. Thus the transverse thresholds tend to $\Lambda_Q(B_r)$ as $j\to\infty$. We use only strict inequalities on either side of $d_0$.

We shall force $v=1-u$ to be positive but small just above $d_0$. By uniform continuity it will remain small just below $d_0$, where the resulting linear equation admits no positive solution.

Prescribe $u=1-g$ on $\partial B_R$ with $0\le g\le2$ smooth in $x_1$, vanishing for $x_1\le\sqrt{R^2-d_0^2/4}$ and equal to $2$ at $Re_1$. A solution would satisfy $-L_Qv=KF(v)\ge0$, with $F(s)=(1-|1-s|)^+$. Thus $v\ge0$ by comparison and $F(v)\le v$, with equality on $[0,1]$.

In fact $v>0$ in $B_R$. We propagate positivity from a neighborhood of $Re_1$ along coordinate segments. Enclose such a segment in a thin cylinder parallel to $e_i$, with top disk where $v$ is bounded below by a positive constant and bottom just beyond the other endpoint. Measure $t$ from the bottom and $z$ from the axis. Since $\Tr\sqrt{Q^{(i)}}<\infty$, \eqref{sp:two} and \eqref{sp:bump} give a transverse bump $\phi$ with $\phi(0)>0$ and $-L_{Q^{(i)}}\phi\le k\phi$ for some $k$. Indeed, construct it on a ball of half the radius and translate a point of positivity to the origin. Now
$$
 L_Q\big(\sinh(At)\phi(z)\big)
 =\sinh(At)\big(q_iA^2\phi+L_{Q^{(i)}}\phi\big)\ge0
$$
for $q_iA^2\ge k$. A small positive multiple lies below $v$ on the boundary. Comparison gives positivity along the segment. Given a target, choose a starting point in the initial neighborhood agreeing with it in all sufficiently high coordinates. A finite coordinate polygon inside the ball can then approximate the joining segment.

Choose $d,\ell$ with $d_0<d-\ell<d<d+\ell<R$. For $j>n$ the slab $|x_j-d|<\ell$ in $B_R$ projects into the $n$-ball of radius $\sqrt{R^2-(d-\ell)^2}$. By scaling, we can fix $n$ so that the first eigenvalue on a slightly larger $n$-ball exceeds $K$. Since $g=0$ on the spherical boundary, use the barrier $H_j$ above with center $d$ and half-width $\ell$. Indeed $-L_Qv\le Kv$ and $-L_QH_j\ge\kappa H_j$ with $\kappa>K$. Proposition~\ref{ex:dirichlet} applies after extending $-Ks$ constantly beyond the relevant range. A common $C$ suffices on the two faces. At height $d$ the quotient of hyperbolic cosines tends to zero, whence
$$
 \sup_{x\in B_R,\ x_j=d}v(x)\longrightarrow0 .
$$
We can therefore arrange that $v\le1$ on a slab $|x_j-d_-|\le\eta$ with $0<d_--\eta<d_-+\eta<d_0$ for all large $j$. Indeed, to pass from height $s$ to $d$ rescale the transverse ball concentrically. The displacement is at most
$$
 |s-d|+\big|\sqrt{R^2-s^2}-\sqrt{R^2-d^2}\big|.
$$
By uniform continuity of $v$ we may first take $d$ and the inner slab sufficiently close to $d_0$, and only afterwards choose $n$ and $j$.

Here $-L_Qv=Kv$. Choose $r,a>0$ with
$$
 R^2-d_0^2<r^2<r^2+a^2<R^2-(d_-+\eta)^2 .
$$
Thus $\Lambda_Q(B_r)<K$. Positivity of $v$ on a closed bounded set would give us no positive lower bound. We need a compact subset of the slab whose finite-dimensional sections still have first eigenvalues strictly below $K$. For $i>N$ take
$$
 a_i^2=a^2\,\frac{\sqrt{q_i}}{\sum_{k>N}\sqrt{q_k}},\qquad
 \sum_{i>N}\frac{q_i}{a_i^2}
 =\frac1{a^2}\left(\sum_{k>N}\sqrt{q_k}\right)^2\longrightarrow0
$$
as $N\to\infty$. Choose $N$ large and then $j>N$ so large that
$$
 \Lambda_Q(B_r)+\frac{\pi^2}{4}\sum_{i>N}\frac{q_i}{a_i^2}
          +\frac{\pi^2q_j}{4\eta^2}<K .
$$
Since $\sum_{i>N}a_i^2=a^2$, the product
$$
 \|P_Nx\|\le r,\qquad |x_j-d_-|\le\eta,\qquad
 |x_i|\le a_i\quad(i>N,\ i\ne j)
$$
lies in the slab inside $B_R$ and is compact by uniform smallness of the tails \cite{Botelho}. Thus $v\ge b_0>0$ there. By separation of variables the first eigenvalues of the interiors of its sections in $E_n$, $n\ge j$, are
$$
 \lambda_N(B_r)+\frac{\pi^2 q_j}{4\eta^2}
 +\frac{\pi^2}{4}\sum_{\substack{N<i\le n\\i\ne j}}\frac{q_i}{a_i^2},
 \qquad \lambda_N(B_r)=\lambda_1(-L_{Q_N},P_NB_r).
$$
These eigenvalues stay uniformly below $K$. Both $N$ and $j$ are now fixed, so the minimum $b_0$ is independent of $n$. Apply Lemma~\ref{gr:envelope} on $B_R$ with source $-KF(v)$. On the product, where $F(v)=v$, we have $v_n^-\ge b_0/2$ and
$$
 -L_{Q_n}v_n^-\ge Kv-b_n\ge(K-2b_n/b_0)v_n^-
$$
for large $n$. Maximizing the ratio of the first eigenfunction to $v_n^-$ gives an interior lower test for $v_n^-$ forcing the eigenvalue to be at least $K-2b_n/b_0$, a contradiction.

\smallskip\noindent
\emph{Fixed sign-changing data.}
Take $\beta(s)=\min\{(-s)^+,(1+s)^+\}$ and $v=-u_\varepsilon$. Then
$$
 -L_Qv=K\min\{v^+,(\varepsilon-v)^+\},\qquad K=\alpha/\varepsilon^2 .
$$
We need zero trace and interior positivity only in the strip $|x_1|<s=R/4$. Indeed, $d_0\to R$, so for small $\varepsilon$ we can choose $d_--\eta>\sqrt{R^2-s^2}$, placing both slabs in this strip for $j>1$. For each fixed $\varepsilon$, uniform continuity of $v$ allows us to take the slabs close enough to $d_0$ that $v\le\varepsilon/2$ in the inner one. There $-L_Qv=Kv$, and the compact product gives the same contradiction. No common modulus of continuity in $\varepsilon$ is required.

Choose smooth $g_+\ge0$ depending on $x_1$, supported in $x_1>R/2$ and positive at $Re_1$. Its $Q$-harmonic extension $h_+$ is positive by propagation. Let $J$ reflect across $x_1=-s$. Since $J(-Re_1)=(R-2s)e_1$, take smooth nonzero $g_-\ge0$ depending on $x_1$, supported near $-Re_1$, with $h_+(Jx)\ge2\|g_-\|_\infty$ on its support. The harmonic extension $h$ of $g=g_+-g_-$ satisfies $h\ge h_+-\|g_-\|_\infty$, hence $h(Jx)\ge g_-(x)$ there.

Let $m\le0$ be the infimum of $h$ on the closed half $x_1\ge-s$. On $\partial(B_R\cap J(B_R))$ we have $h(x)+h(Jx)\ge m$. Indeed, on the spherical part $x_1\le-s$, either $g(x)=0$ and $Jx$ lies in the right half, or the sum is nonnegative by construction. Reflection treats the rest. Since $J$ preserves $L_Q$, comparison with $m-h\circ J$ gives $h\ge m/2$ on the plane. Comparison on the right half gives $m\ge m/2$, hence $h\ge0$ there and $h>0$ inside by propagation. Prescribing $-g$ for $u_\varepsilon$ now gives $v\ge h$, as required.

\smallskip\noindent
\emph{Diffusions with a kernel.}
On each slice $z+H_0$, $z\in\ker Q$, subsolutions and supersolutions restrict to subsolutions and supersolutions for the diffusion $Q|_{H_0}$. Indeed, at an upper contact $x_*$ on the slice, extend the test constantly in the kernel variables and add
$$
 \|P_{H_0}(x-x_*)\|^4+j\|P_{\ker Q}(x-x_*)\|^2 ,
$$
where the projections are orthogonal. On a small product of closed balls take a maximum of the difference up to a perturbation tending to zero in $C^2$ \cite{BP}. The kernel displacement tends to zero by boundedness. Uniform continuity and the fourth power then force the other displacement to vanish as well. The quadratic has zero $Q$-trace, so the inequality passes to the limit. Lower tests are treated likewise.

If $H_0$ is infinite dimensional, prescribe the same data as above, depending only on $x_1$. Restriction to $H_0$ gives the contradiction. If $H_0$ is finite dimensional, take orthonormal $a_1,a_2\in\ker Q$. For the same profile prescribe $v=-u_\varepsilon=g(\langle x,a_1\rangle)$ on the sphere, where $g$ is smooth, zero on $[-R/4,0]$, positive on $(0,R]$ and negative near $-R$.

For fixed small $\varepsilon$ let $K=\alpha/\varepsilon^2>\Lambda$. On the slice at $z$ the first eigenvalue is $\Lambda R^2/(R^2-\|z\|^2)$. For $z=(d_0+t)a_2$ and small $t>0$ this exceeds $K$, so zero boundary values force $v=0$ by comparison. By continuity $v$ vanishes on the closed slice at $d_0a_2$. Now take
$$
 z=(d_0-t)a_2+t a_1 .
$$
Since $\|z\|^2=d_0^2-2d_0t+2t^2<d_0^2$ for small $t>0$, the first eigenvalue is below $K$. Yet $v\ge g(t)>0$ by the minimum principle and $v\le\varepsilon/2$ by uniform continuity, after rescaling the slice onto the one at $d_0a_2$. Thus $-L_Qv=Kv$. Testing from below where the ratio of the first eigenfunction to $v$ is largest gives the opposite eigenvalue inequality.
\end{proof}

\subsection{Comparison between two prescribed levels}
In constructing a free boundary we may choose the domain and the trace together. This allows us to dispense with the spectral restriction.

Write $x=te+z$, $Qe=qe$, $\|e\|=1$, $q>0$, $z\in e^\perp$, and suppose $\tau_0=\tau-q>0$. On $\mathcal C=\{|t|<T,\ \|z\|<R\}$ let $W\in\mathrm{BUC}(\overline{\mathcal C})$ satisfy
$$
 c(s-t)\le W(s,z)-W(t,z)\le C(s-t)\qquad(s>t),\quad c>0 .
$$
Choose $m>0$ with $\sup_z W(-T,z)<-m<m<\inf_z W(T,z)$. Set $D=\mathcal C\cap\{|W|<m\}$ and assume $W$ is $Q$-harmonic with bounded $D_QW$ in $m-\sigma<|W|<m$ for some $0<\sigma<m$.

\begin{auxiliarytheorem}\label{di:level}
Let $f$ be Lipschitz and vanish outside $(-m,m)$. There is a unique solution of $L_Qu=f(u)$ in $D$ with trace $W$. It compares with every subsolution or supersolution ordered with it on $\partial D$, and its vertical difference quotients are bounded above and away from zero.
\end{auxiliarytheorem}

\begin{proof}
Fix $\mu>\mathrm{Lip}(f)$ and put $G(r)=\mu r-f(r)$. Starting at $u_0^\pm=\pm m$, iterate
\begin{equation}\label{di:iter}
 (\mu-L_Q)u_{n+1}^\pm=G(u_n^\pm),\qquad u_{n+1}^\pm|_{\partial D}=W .
\end{equation}
We shall slide the lower iterate against the upper one, shortening the displacement by a fixed proportion at each step.

\smallskip\noindent
\emph{Barriers.}
Since $G$ maps $[-m,m]$ increasingly onto $[-\mu m,\mu m]$, the constants $\pm m$ bound all iterates. At a lateral point $y$ use $W(y)\pm B_y$ with
$$
 B_y(x)=\eta+C_\eta\|x-y\|^2+L_\eta(R^2-\|z\|^2).
$$
Choose $C_\eta$ from the modulus of $W$ to dominate $|W(x)-W(y)|$ on $\partial D$, then $L_\eta$ so $L_QB_y=2C_\eta\tau-2L_\eta\tau_0\le-2\mu m$.

Put $d_\pm=m\mp W$. At the top use the lower barrier $m-P(d_+)$ and at the bottom the upper barrier $-m+P(d_-)$, where
$$
 P(r)=Ar-Br^2,\qquad Bqc^2\ge\mu m,\quad A>2B\sigma+2m/\sigma .
$$
Indeed $P(r)\ge r$ for $0\le r\le\sigma$, $P(\sigma)>2m$ and $L_QP(d_\pm)=-2B\|D_QW\|^2\le-2Bqc^2$ on $0<d_\pm<\sigma$. The chain rule follows by composing tests with $P^{-1}$, since $P'>0$ and intrinsic derivatives agree at contact. Truncate the barriers at $\mp m$. They are already constant near $d_\pm=\sigma$ and extend by those constants. Taking suprema and infima with the lateral barriers gives uniformly continuous barriers in Lemma~\ref{di:proper}. Thus the iterates exist and
$$
 -m\le u_n^-\le u_{n+1}^-\le u_{n+1}^+\le u_n^+\le m .
$$
For either iterate $v=u_n^\pm$, $n\ge1$, we have $m-v\le Ad_+$ and $m+v\le Ad_-$.

We also need a lower bound independent of $n\ge1$,
\begin{equation}\label{di:gap}
 m\mp u_n^\pm\ge\theta d_\pm,\qquad\theta>0 .
\end{equation}
The left sides are supersolutions of $(\mu-L_Q)v=0$ with trace $d_\pm$. Take $\chi(r)=1-(1-2r/\sigma)_+^3$ and $H_\pm=e^{\mp kt}\chi(d_\pm)$. Where $\chi'>0$,
$$
 e^{\pm kt}L_QH_\pm=qk^2\chi+2qk\chi'W_t+\chi''\|D_QW\|^2 .
$$
For $k$ large this dominates $\mu\chi$, since $W_t\ge c$ and $\chi+\chi'$ stays positive. On the constant part the inequality is immediate, including at $d_\pm=\sigma/2$, where $\chi(d_\pm(x+Q^{1/2}h))=1+o(\|h\|^2)$ by intrinsic differentiability. Testing along the eigenvectors and summing justifies the inequality there. Since $H_\pm$ are comparable to $d_\pm$, small multiples give \eqref{di:gap}.

\smallskip\noindent
\emph{Reflection.}
The upper bounds above and the lateral trace yield $|v(t,z)-v(t',z)|\le C_1|t-t'|$ whenever one point belongs to $\partial D$. For $t>a$ with both $(t,z),(2a-t,z)$ in $D$, compare $v(t,z)$ with
$$
 v(2a-t,z)\pm H(t-a),\qquad H(r)=2C_1r+2m(1-e^{-r\sqrt{\mu/q}}).
$$
Reflection preserves $L_Q$. Since $\mu H-qH''=2\mu C_1r+2\mu m$, the correction dominates the difference of the sources. At the boundary the points coincide or one lies on $\partial D$. Lemma~\ref{di:proper} with $a=(t+t')/2$ gives the vertical Lipschitz bound $L=C_1+m\sqrt{\mu/q}$, independent of $n$.

\smallskip\noindent
\emph{Sliding.}
For $s>0$ let $D_s=D\cap(D-se)$ and $w_{n,s}(x)=u_n^-(x+se)-u_n^+(x)$. On $\partial D_s$ both points are lateral, $x$ is at the bottom, or $x+se$ at the top. Thus \eqref{di:gap} gives $w_{n,s}\ge\rho s$ there, $\rho=c\min\{1,\theta\}$, $n\ge1$. If $w_{n,s}\ge0$ in $D_s$, then $G(u_n^-(x+se))\ge G(u_n^+(x))$ there, since $G$ is increasing. Comparison of the translated lower iterate with $u_{n+1}^++\rho s\exp(\sqrt{\mu/q}\,(t-T))$ yields
$$
 w_{n+1,s}\ge\kappa s,\qquad\kappa=\rho\exp(-2T\sqrt{\mu/q}).
$$

Increasing $L$ if needed, put $\lambda=1-\kappa/L\in(0,1)$. We claim $w_{n,s}\ge0$ for $s\ge s_n=2T\lambda^{n-1}$. Initially the overlap is empty. Given the claim at step $n$, fix $r\ge s_{n+1}$ and $x\in D_r$. Let $S$ be the smaller of $r/\lambda$ and the distance upward to the top. Then
$$
 u_{n+1}^-(x+Se)-u_{n+1}^+(x)\ge\kappa S
$$
by \eqref{di:gap} at the top and by the preceding comparison otherwise, since then $S=r/\lambda\ge s_n$. Shortening the shift to $r$ costs at most $L(S-r)\le\kappa S$. This proves the claim.

At shift $s_n$, using the common value $m$ if the shift reaches the top, we obtain $0\le u_n^+-u_n^-\le Ls_n$. The common uniform limit solves the equation by comparison with constant shifts in \eqref{di:iter}. Passing to the limit at fixed $s>0$ gives the slope bounds $\kappa,L$, also up to the ends by continuity.

Finally, any subsolution with trace below $W$ is at most $m$ by comparison for zero reaction on the set where it exceeds $m$. Monotonicity and Lemma~\ref{di:proper} place it below every upper iterate. The reverse argument applies to supersolutions.
\end{proof}

The choice of boundary values in Theorem~\ref{di:level} is essential. Suppose $Q$ is injective with $\Tr\sqrt Q<\infty$. In any ball inside $D$ take a nonzero $0\le\phi\le1$ as in \eqref{sp:bump}. For the profile $\beta(s)=\min\{(-s)^+,(1+s)^+\}$ used above, choose $0<\varepsilon<m$ with $\alpha/\varepsilon^2>k$. Then $0$ is a solution, whereas $w=-c\phi$, $0<c<\varepsilon/2$, satisfies
$$
 L_Qw\le kc\phi\le f_\varepsilon(w).
$$
Both functions vanish on $\partial D$, yet $0>w$ somewhere in $D$. Thus comparison can fail on the same domain for a different trace.

\section{Prescribing the interface and the incoming slope}\label{rc:sec}

Let us prescribe the graph $\Gamma$ and the slope with which the solution reaches it from the negative phase. We first seek the nearby level surfaces, leaving the boundary values free. If we used the slope itself as an unknown, its equation would contain the full reaction, of order $\varepsilon^{-1}$. Passing to the difference between the squared intrinsic slope and twice the primitive of the reaction removes this difficulty.

\subsection{The class of graphs}
Recall that $x=te+z$, $z\in H_e=e^\perp$ and $Q=q\oplus A$. In coordinates diagonalizing $A$, passing from $z_j+s_jy_j$ to $y_j$ at a fixed base point $z$, with $0<s_j\le1$, replaces the eigenvalues $\lambda_j$ by $\lambda_j/s_j^2$. As long as these still have finite sum, we can require analyticity of the data in $y$ alone. The possibility of taking $s_j$ very small will be decisive in Section~\ref{ro:section}.

More generally, write
\begin{equation}\label{rc:factor}
 A=S\widehat A S^*,
\end{equation}
where $S:Y\to H_e$ is bounded and linear, $S^*$ its adjoint and $\widehat A$ a nonnegative self-adjoint trace class operator on a real separable Hilbert space $Y$. We call $(t,y)\mapsto te+z+Sy$ a slice through $z$. Assume $g,b$ bounded and uniformly continuous near zero, $g(0)=0$, $b(0)>0$, and that
$$
 g_z(y)=g(z+Sy),\qquad b_z(y)=b(z+Sy)
$$
extend holomorphically to a common ball about zero in the complexification $Y+\mathrm iY$, with a uniform bound for $z$ near zero. For $S=I$ this is ordinary real analyticity, equivalently local expansion in a convergent series of continuous homogeneous polynomials \cite{Dineen}. As before, $\beta$ is Lipschitz and we require $\Tr A>0$ only for the Dirichlet problem.

\begin{proposition}\label{rc:full}
Theorem~\ref{rc:signed} holds for these data, with error $O(\|h\|^2)$ in \eqref{in:expansion}. Both branches of $W$ extend analytically across the graph on each slice. For constant $b$ one has $W=P_{a,b}(V)$ with $V$ $Q$-harmonic across $\Gamma$ and $\|D_QV\|=1$ there.
\end{proposition}

\subsection{Following the level surfaces}
We first work with ordinary analytic data. Let $t=h(s,z)$ describe the level $U=s$, and put
$$
 p=h_s>0,\qquad w=D_zh,\qquad d=q+\langle Aw,w\rangle .
$$
Differentiating $U(h(s,z),z)=s$ gives $U_t=1/p$, $D_zU=-w/p$ and
$$
 L_QU=-\frac{d p_s}{p^3}+\frac{2\langle Aw,D_zp\rangle}{p^2}
                  -\frac{\Tr(A D_zw)}p,
 \qquad \|D_QU\|^2=\frac d{p^2}.
$$
For $L_QU=B'(U)$ the equation for $p_s$ still contains the large term $B'(s)$. It cancels upon differentiating $E=d/p^2-2B(s)$. Indeed, $w_s=D_zp$ and $d_s=2\langle Aw,D_zp\rangle$. Substitution gives
\begin{equation}\label{rc:inverse-system}
 \begin{aligned}
 h_s&=p,\qquad w_s=D_zp,\qquad p=\frac{\sqrt d}{\sqrt{E+2B(s)}},\\
 E_s&=\frac2p\Tr(A D_zw)-\frac2{p^2}\langle Aw,D_zp\rangle,\\
 (h,w,E)|_{s=0}&=(g,Dg,b^2).
 \end{aligned}
\end{equation}
Conversely, $w=D_zh$ is preserved and the calculation reverses wherever $B$ is $C^1$. We may now allow any $0\le B\le L$ continuous on either side of zero with one-sided limits there. We read \eqref{rc:inverse-system} in integral form, starting at zero with the same triple $(g,Dg,b^2)$ on both sides. The differential identities hold separately for $s<0$ and $s>0$. In particular,
$$
 h_s(0^\pm,z)=\frac{\sqrt{q+\langle ADg(z),Dg(z)\rangle}}
                         {\sqrt{b(z)^2+2B(0^\pm)}} .
$$
For the step $B(s)=\alpha M\mathbf 1_{\{s>0\}}$, the incoming slope is therefore $b(z)$ and the squared intrinsic slope increases by $2\alpha M$.

Write $|\cdot|_r$ for the supremum norm on the complex ball of radius $r$. Fix bounds on $|g|_R,|b|_R$ and a lower bound $b(0)\ge b_*>0$. The constants and radii in the next lemma depend only on these bounds, $R,q,\Tr A$ and $L$.

\begin{lemma}\label{rc:inverse}
System \eqref{rc:inverse-system} has a unique local solution $X=(h,w,E)$ holomorphic in $z$ and continuous in $s$ in the supremum norm on smaller complex balls, with $c\le p\le C$ at real points on either side of zero. For some $s_0,r_*>0$,
\begin{equation}\label{rc:inverse-stability}
 \sup_{|s|\le s_0}|X(s)-\widetilde X(s)|_{r_*}
 \le C\left(|g-\widetilde g|_R+|b-\widetilde b|_R+
             \int_{-s_0}^{s_0}|B-\widetilde B|\,ds\right).
\end{equation}
For constant $B$ the solution is jointly analytic, with the same dependence on the initial data on smaller complex balls.
\end{lemma}

\begin{proof}
We measure the difference of the primitives in $L^1$, since a continuous transition cannot approach a step uniformly. Write $X_0=(g,Dg,b^2)$ and extend scalar products bilinearly. In a fixed neighborhood of $X_0(0)$ we have
$$
 \operatorname{Re}d\ge q/2,\qquad \operatorname{Re}(E+2B)\ge b_*^2/2 .
$$
Taking the square roots positive on the real axis, we can write the right-hand side of \eqref{rc:inverse-system} as
$$
 \mathcal F_B(X)=a_B(X)+\mathcal L_B(X)D_zX .
$$
Indeed, $D_zp$ is linear in $D_zX$ and $|\Tr(AZ)|\le\Tr A\,\|Z\|$. The coefficients and their $B$ derivatives are bounded and holomorphic in $X$, uniformly for $0\le B\le L$.

We compensate for the differentiation in $z$ by decreasing the radius of analyticity. Put $r(s)=r_0-\lambda s$ for $0\le s\le T=r_0/(2\lambda)$. For a series $F(s,z)=\sum_{j\ge0}F_j(s)[z^j]$ whose symmetric multilinear coefficients depend continuously on $s$, use the norm
$$
 \|F\|_*=\sum_{j\ge0}\sup_{0\le s\le T}r(s)^j\|F_j(s)\| .
$$
Here $[z^j]$ denotes evaluation on $j$ copies of $z$. Completeness follows from that of the spaces of bounded multilinear maps \cite[Chapter~2]{Botelho}. Symmetrization does not increase the multilinear norm, so products under any bilinear map of norm one satisfy $\|FG\|_*\le\|F\|_*\|G\|_*$. Moreover,
$$
 \left\|\int_0^s F(v)\,dv\right\|_*\le T\|F\|_*,
 \qquad
 \left\|\int_0^s G(v)D_zF(v)\,dv\right\|_*
       \le \frac{2}{\lambda}\|G\|_*\|F\|_* .
$$
Indeed, the product of $G_j$ and the derivative of $F_{k+1}$ contributes to degree $n=j+k$ with factor
$$
 (k+1)\int_0^s\frac{r(s)^n}{r(v)^{n+1}}\,dv
 =\frac{k+1}{n\lambda}\left(1-\frac{r(s)^n}{r_0^n}\right)\le\frac2\lambda
$$
for $n\ge1$, and at most $(\log 2)/\lambda$ for $n=0$.

A holomorphic function bounded by $M_0$ on a ball of radius $\rho$ has Taylor coefficients of norm at most $M_0(e/\rho)^j$ at the center. Indeed, the coefficient of $t_1\cdots t_j$ in $F(\sum_i t_i v_i)$ at the origin is $j!\,F_j[v_1,\ldots,v_j]$. Apply Cauchy's estimate for unit $v_i$ on circles of radii approaching $\rho/j$, and use $j^j/j!\le e^j$.

For $r_0$ small, $X_0$ is close to its constant term in $\|\cdot\|_*$. Expand $a_B,\mathcal L_B$ about this term, taking $B(0^+)$ at the origin on the positive half-interval. Summing the geometric majorants gives uniform bounds on a small ball about $X_0$ and, on this ball,
$$
 \|a_B(X)-a_B(Y)\|_*+\|\mathcal L_B(X)-\mathcal L_B(Y)\|_*
 \le C\|X-Y\|_* .
$$
The two integral estimates thus give a Lipschitz constant at most $C(T+\lambda^{-1})$ for the map
$$
 X\longmapsto X_0+\int_0^s\mathcal F_{B(v)}(X(v))\,dv
$$
whose displacement at $X_0$ has the same bound. Taking $\lambda$ large, we obtain a contraction with constant at most $1/2$ mapping the ball into the concentric ball of half the radius. Its fixed point \cite{Botelho} is real for real data by conjugation and satisfies the stated bounds on $p$. Any other locally bounded solution, continuous in $s$ on smaller complex balls, enters the same contraction ball after shrinking the radii and time interval by the Taylor estimate. Negative $s$ is treated by reversing time. For constant $B$ we can integrate along complex radii with $r(|s|)$ in the norm.

To prove \eqref{rc:inverse-stability}, we need one derivative to spare. Keep $\lambda$ fixed and use the smaller radii
$$
 \rho(s)=r_0/4-\lambda s,\qquad 0\le s\le s_0=r_0/(8\lambda).
$$
Denote the corresponding norm by $\|\cdot\|_\rho$. Since $\rho(s)\le r(s)/2$, differentiating the term of degree $j$ costs at most
$$
 \frac{j\rho(s)^{j-1}}{r(s)^j}\le\frac{4}{r_0}\,j2^{-j}.
$$
Thus $\|D_z\widetilde X\|_\rho$ is uniformly bounded. Write $\Delta B=B-\widetilde B$. Integrating in the parameter between the two values of the primitive, we have
$$
 (\mathcal F_{B(v)}-\mathcal F_{\widetilde B(v)})(\widetilde X(v))
 =\Delta B(v)H(v),\qquad \|H\|_\rho\le C,
$$
by the same bounds on the coefficients and their parameter derivatives. Since $\rho(s)\le\rho(v)$ for $v\le s$,
$$
 \begin{aligned}
 \left\|\int_0^s\Delta B(v)H(v)\,dv\right\|_\rho
 &\le\sum_{j\ge0}\sup_s\int_0^s|\Delta B(v)|\,\rho(s)^j\|H_j(v)\|\,dv\\
 &\le\|\Delta B\|_{L^1(0,s_0)}
       \sum_{j\ge0}\sup_v\rho(v)^j\|H_j(v)\|\\
 &\le C\|\Delta B\|_{L^1(0,s_0)} .
 \end{aligned}
$$
For close initial data both solutions lie in a common contraction ball, by the margin left above. Subtract their integral equations and absorb $\frac12\|X-\widetilde X\|_\rho$. Cauchy's estimate on the initial triples and the same argument for negative $s$ give \eqref{rc:inverse-stability} with $r_*=r_0/8$. For separated data the uniform bounds suffice.
\end{proof}

By monotone inversion, $s=U(t,z)$ is defined in a uniform neighborhood of the graph and satisfies the same stability estimate in value. It is $C^2$ wherever $B$ is $C^1$, by \eqref{rc:inverse-system} and the Cauchy estimates on smaller balls. For constant $B$ inversion is analytic on uniform smaller balls, since $h_s$ stays away from zero at real points and Cauchy's estimates bound the second derivatives. The analytic inverse and its first two derivatives there depend Lipschitz continuously on the data.

\subsection{Agreement on overlapping slices}
We apply Lemma~\ref{rc:inverse} on each slice in \eqref{rc:factor} with $\widehat Q=q\oplus\widehat A$.

\begin{lemma}\label{rc:slices}
The inverses for $(g_z,b_z)$ define a single bounded uniformly continuous function $U_B$ on a common neighborhood
$$
 \{te+z:\|z\|<R_1,\ |t-g(z)|<d_1\}.
$$
It vanishes on $\Gamma$, has vertical difference quotients between two positive constants and solves $L_QU_B=B'(U_B)$ wherever $B$ is $C^1$. Moreover,
$$
 \|U_B-U_{\widetilde B}\|_\infty
 \le C\int_{-s_0}^{s_0}|B-\widetilde B|\,ds .
$$
\end{lemma}

\begin{proof}
Write $h_z(s,y)$ for the height obtained from $(g_z,b_z)$. For small real $k\in Y$, uniqueness gives
$$
 h_{z+Sk}(s,y)=h_z(s,y+k)
$$
since translation preserves the equation and identifies the data. The uniqueness neighborhood is uniform. Indeed, on a smaller ball Cauchy's estimates bound the right-hand side of \eqref{rc:inverse-system}, so both solutions differ from their common initial data by $O(|s|)$. The Taylor estimate then places both in the same contraction ball on uniformly smaller radii. Inverting $t=h_z(s,0)$ defines $U_B$ and recovers the given inverse on each slice. The bounds follow from Lemma~\ref{rc:inverse}.

Shrink the tube so the inverses at nearby base points are defined at a common height. At fixed height the variation of $U_B$ between $z$ and $z'$ is controlled by $C(|g_z-g_{z'}|_r+|b_z-b_{z'}|_r)$ for some $r>0$. This tends uniformly to zero. Indeed, the real derivatives at zero of each fixed order are uniform limits of mixed difference quotients by Cauchy's estimates. For fixed increments these depend uniformly continuously on $z$. Complexification increases the multilinear norm in degree $j$ by at most $2^j$, and on a smaller ball the Taylor tails are uniformly small.

Finally an ambient test restricts to a test on the slice through the contact point. Writing $\mathcal T(t,y)=te+Sy$, we have $\mathcal T\widehat Q\mathcal T^*=Q$, hence
$$
 \Tr(\widehat Q\mathcal T^*X\mathcal T)=\Tr(QX)
$$
for every bounded self-adjoint $X$. The classical equation on the slice thus gives the viscosity equation in $H$.
\end{proof}

The change of variables preserves the length of the intrinsic gradient. Indeed, for $J=\mathcal T(\widehat Q)^{1/2}$ we have $JJ^*=Q$, whence $\|J^*x\|=\|Q^{1/2}x\|$. Thus $Q^{1/2}x\mapsto J^*x$ extends by continuity to an isometry $\mathcal U$ from $H_0$ onto $(\ker J)^\perp$, the closure of the range of $J^*$ \cite{Botelho}. Extending by zero on $\ker Q$ gives $J\mathcal U=Q^{1/2}$. The intrinsic slice gradient $\widehat p$ is perpendicular to $\ker J$, since these displacements leave the point fixed. Substituting $\mathcal Uh$ into the slice expansion therefore gives the gradient $\mathcal U^*\widehat p$ of the same length and preserves a quadratic remainder.

\subsection{Fixing the boundary values}

\begin{proof}[Proof of Theorem~\ref{rc:signed} and Proposition~\ref{rc:full}]
Take
$$
 B_\varepsilon(s)=\int_{-\infty}^s f_\varepsilon(v)\,dv,
 \qquad B_0(s)=\alpha M\mathbf 1_{\{s>0\}} .
$$
Call the solutions of Lemma~\ref{rc:slices} $U_\varepsilon$ and $W$, respectively. Since
$$
 \int_{\mathbb R}|B_\varepsilon-B_0|\,ds
 =\alpha\varepsilon\int_{-1}^1 |v|\beta(v)\,dv ,
$$
we have $\|U_\varepsilon-W\|_\infty\le C\varepsilon$ on a common neighborhood.

Each branch of $W$ extends harmonically across the graph by keeping its primitive constant. At $x=g(z)e+z$ the intrinsic slice gradients are
$$
 \frac{(\sqrt q,-(\widehat A)^{1/2}Dg_z(0))}{\partial_s h_z(0^\pm,0)} .
$$
By \eqref{rc:inverse-system} their lengths are $a(z)$ and $b(z)$. Transferring the two Taylor expansions to $H$ gives \eqref{in:expansion} with quadratic error. Indeed, if the sign of the linear term disagrees with that of the phase, the term itself is $O(\|h\|^2)$. For constant $b$, let $V$ correspond to $B\equiv0$ and unit incoming slope. The inverses of $aV$ and $bV$ for the respective constant primitives have the same initial $E$, since $a^2-2\alpha M=b^2$. Uniqueness gives $W=P_{a,b}(V)$.

Choose a cylinder $\mathcal C=\{|t|<T,\ \|z\|<R\}$ at positive distance from the complement of this neighborhood with $\sup_{\|z\|\le R}|g(z)|<T/2$. For small $m>0$, $W(-T,z)<-m<m<W(T,z)$ uniformly. Near the two end levels $W$ is harmonic with bounded intrinsic gradient. Thus, when $\Tr A>0$, Theorem~\ref{di:level} gives existence on $D=\mathcal C\cap\{|W|<m\}$ and comparison with the solution of trace $W$ for $\varepsilon<m$. When $\Tr\sqrt Q=\infty$, Proposition~\ref{ex:dirichlet} also allows any sufficiently small ball about zero. In either case the solution $u_\varepsilon$ with datum $W$ is the least supersolution.

The boundary values of $U_\varepsilon$ still vary with $\varepsilon$. To remove this dependence, translate vertically by $k\varepsilon$. For fixed $k$ large, the lower bound on the vertical difference quotients gives
$$
 U_\varepsilon(x-k\varepsilon e)\le W(x)\le U_\varepsilon(x+k\varepsilon e)
 \qquad(x\in\partial D).
$$
Both translates solve \eqref{in:equation}. They enclose $u_\varepsilon$ in $D$ by comparison, and the upper bound on the same quotients gives $\|u_\varepsilon-W\|_\infty\le C\varepsilon$.
\end{proof}

Two consequences are useful. First, for $d=\dist(x,\partial D\cup\Gamma)>C\varepsilon$,
$$
 \|D_Qu_\varepsilon(x)-D_QW(x)\|\le C\varepsilon/d .
$$
Indeed $|W|\ge cd/2$ on $B_{d/2}(x)$ by vertical growth. Both functions are $Q$-harmonic there, as is their difference. To see the latter, subtract the finite-dimensional heat approximations in Lemma~\ref{gr:heat}. Their difference solves the homogeneous heat equation on each section. For an upper test at any interior point $x_0$, add $\|y-x_0\|^4+(t-1)^2$ and restrict to the section through $x_0$. Uniform convergence forces the maxima to approach $(x_0,1)$, and the projected traces converge since $Q$ is of trace class. Lower tests are handled in the same way. Apply the harmonic estimate of Section~\ref{gr:sec} to the difference.

Second, write $F_{\varepsilon,\ell}=\partial_D\{u_\varepsilon>\ell\}$. For any $K\subset D$ a positive distance from $\partial D$ and all sufficiently small $\varepsilon$, uniformly for $|\ell|\le\varepsilon$,
$$
 \sup_{y\in K\cap F_{\varepsilon,\ell}}\dist(y,\Gamma\cap D)
 +\sup_{y\in K\cap\Gamma}\dist(y,F_{\varepsilon,\ell})\le C\varepsilon ,
$$
where an empty set contributes zero. Indeed, $|W|\le(C+1)\varepsilon$ on $F_{\varepsilon,\ell}$, so vertical growth gives the first bound. Conversely, a vertical segment of length $O(\varepsilon)$ about any point of $K\cap\Gamma$ reaches values on both sides of $\ell$. On the domain between the levels $\pm m$, strict vertical increase by Theorem~\ref{di:level} gives a single graph $t=g_{\varepsilon,\ell}(z)$ over $\|z\|<R$, uniformly continuous by monotone inversion, with $\|g_{\varepsilon,\ell}-g\|_\infty\le C\varepsilon$.

\begin{remark}
The expansion implies the viscosity Bernoulli condition. If $P_{A_+,A_-}(\phi)$ touches $W$ from above at $x\in\Gamma$, with $A_\pm>0$, $\phi(x)=0$ and $D_Q\phi(x)$ defined, then
$$
 \|D_Q\phi(x)\|^2(A_+^2-A_-^2)\ge2\alpha M .
$$
Indeed, testing in opposite directions perpendicular to $n_x$ gives $D_Q\phi(x)=\lambda n_x$. Testing along $\pm n_x$ gives $\lambda>0$, $\lambda A_+\ge a(z)$ and $\lambda A_-\le b(z)$. At a lower contact $\lambda$ is again positive, while $\lambda A_+\le a(z)$ and $\lambda A_-\ge b(z)$, reversing the jump inequality. To see why the class of tests matters, freeze $a,b$ at $x$. The functions $\phi(y)=P_{a,b}^{-1}(W(y))\pm\|y-x\|^2$ furnish the two contacts, with $D_Q\phi(x)=n_x$ by \eqref{in:expansion}. If $n_x\notin\operatorname{ran}Q^{1/2}$, no test differentiable in the ambient norm can touch from either side.
\end{remark}

\section{The geometry of the free boundary}\label{ro:section}

Fix an injective $Q$ on an infinite-dimensional $H$. We shall keep the direction $e$, the Lipschitz profile $\beta$ and the incoming slope $b>0$ fixed throughout. The freedom we have in prescribing the interface comes from a simple observation. Having chosen the wavelength of an oscillation, we can always find a new direction in which the diffusion is small compared with the square of that wavelength.

\subsection{Two families of solutions}
Let $r_j=4^{-j}$. In an orthonormal eigenbasis of $A$ on $H_e=e^\perp$ select a subsequence, denoted by $(e_j)$, with eigenvalues $\lambda_j\le r_j^8$. In \eqref{rc:factor} take
$$
 Se_j=r_j^2e_j,\qquad \widehat A e_j=(\lambda_j/r_j^4)e_j,
$$
and $S=I$, $\widehat A=A$ on the orthogonal complement of their closed span. Then $\widehat A$ has finite trace and $A^{1/2}=S(\widehat A)^{1/2}$.

Both constructions give graphs $t=g(z)$ through zero for which $g_z(y)=g(z+Sy)$ extends holomorphically to the complex ball $\|y\|<2$, with supremum norm at most $C\delta$ for an arbitrarily small $\delta>0$. We estimate $\|g_z-g_{z'}\|_\infty$ below, in the same norm. By Proposition~\ref{rc:full}, with $a=\sqrt{b^2+2\alpha M}$, we obtain
$$
 u=P_{a,b}(V),\qquad V(g(z)e+z)=0,\qquad 0<c\le\partial_tV\le C.
$$
In particular, $cs\le\pm u(x\pm se)\le Cs$ for $x\in\Sigma$ and small $s>0$. For all sufficiently small $\varepsilon$ the unique solutions of \eqref{in:equation} with fixed boundary values $u$ satisfy
$$
 \|u_\varepsilon-u\|_{L^\infty(D)}\le C\varepsilon,\qquad
 \|u-P_{a,b}(t/\sqrt q)\|_{L^\infty(D)}\le C\delta .
$$
Indeed, Lemma~\ref{rc:slices} with zero primitive and unit slope bounds the oscillation of $V$ between $z$ and $z'$ at equal heights by $C\|g_z-g_{z'}\|_\infty$. Applying this dependence on the data to $g$ and the zero graph gives the second estimate, since the latter yields $V=t/\sqrt q$. The first follows on the domain between the levels $\pm m$ of $u$ in a small cylinder, as in Section~\ref{rc:sec}. These domains contain a common ball about zero, which itself will do if $\Tr\sqrt Q=\infty$.

Put $X(z)=g(z)e+z$. Since $A^{1/2}=S(\widehat A)^{1/2}$, the graphs are analytic in the intrinsic variables. At $x=X(z)$, differentiating $V(X(z))=0$ and recalling $\|D_QV(x)\|=1$ gives
$$
 h_x=D_QV(x)=\frac{\sqrt q\,e-D_Ag(z)}{\sqrt{q+\|D_Ag(z)\|^2}} .
$$
Taylor's formula therefore gives, at \emph{every} $x\in\Sigma$, uniformly for $\|h\|\le R$,
$$
 \frac{u(x+rQ^{1/2}h)}r=P_{a,b}(\langle h_x,h\rangle)+O_R(r).
$$
In the intrinsic metric both interfaces thus have quadratic contact with their tangent planes. Their behavior in the original norm will be quite different.

\subsection{Area of a graph}
Write $\gamma$ and $\gamma'$ for the centered Gaussian measures with covariances $Q$ and $A$, respectively. In orthonormal eigenvector coordinates these are products of the densities $\rho_s(t)=(2\pi s)^{-1/2}\exp(-t^2/(2s))$, with $s$ the corresponding eigenvalue \cite[Chapter~1]{DPZ}. The integral of the squared norm equals the trace, so these products give full measure to the corresponding Hilbert spaces. Thus $d\gamma=\rho_q(t)\,dt\,d\gamma'(z)$. There is a natural reason to use this measure. The space $Q^{1/2}H$, with the norm $\|Q^{1/2}h\|_Q=\|h\|$ suggested by Theorem~\ref{gr:trace}, is the Cameron--Martin space of $\gamma$ \cite[Sections~1.3.2 and 3.3.1]{DPZ}.

For $E=\{te+z:t>g(z)\}$ and a Borel set $G\subset H$ we have
\begin{equation}\label{pe:graph}
 P_\gamma(E;G)=\int_{X^{-1}(G)}\rho_q(g)\sqrt{q+\|D_Ag\|^2}\,d\gamma'.
\end{equation}
To see this, recall that Gaussian perimeter is the total variation of the vector measure $\mu$ defined by
$$
 \int_E\operatorname{div}_\gamma\Phi\,d\gamma
 =-\int_H\langle\Phi,d\mu\rangle ,
$$
for smooth bounded fields with bounded derivatives in finitely many eigenvector coordinates \cite{AMMP,AMP,Hino}. A coordinate of variance $s$ contributes $\sqrt s\,\partial_i\Phi_i-x_i\Phi_i/\sqrt s$ to this divergence. Vertical integration from $g(z)$ to infinity gives the boundary term $-\sqrt q\,\rho_q(g)\Phi_e(X(z))$. In a horizontal coordinate of variance $\lambda$, differentiation of the lower limit gives $+\rho_q(g)\sqrt\lambda\,\partial_i g\,\Phi_i(X(z))$ after integration by parts. Each coordinate derivative is bounded, since the corresponding coordinate of $S$ is positive and the slice derivatives are uniformly bounded. Thus
$$
 \mu(G)=\int_{X^{-1}(G)}\rho_q(g)(\sqrt q\,e-D_Ag)\,d\gamma'.
$$
The uniform bound on $D_Ag$ from Cauchy's estimate makes this a finite vector measure. The coordinate calculation extends by projection to arbitrary directions $Q^{1/2}h$. Indeed, the squared $L^2(\gamma)$ error in truncating the Gaussian series $\sum_i h_ix_i/\sqrt{q_i}$ after $N$ terms is $\sum_{i>N}h_i^2$. Since orthogonal projection onto $H_e$ inverts $X$, taking variation gives \eqref{pe:graph}, with inner normal represented by $h_x$ on $\Sigma$. The corresponding unit vector in the Cameron--Martin space is $Q^{1/2}h_x$. We use this formula for the global epigraph, restricting its perimeter to $D$.

In particular both graphs are Lipschitz in the intrinsic directions, the notion of Lipschitz regularity in the rectifiability question of Ambrosio, Miranda and Pallara \cite[Section~7]{AMP}. The assertion about Lipschitz graphs in Theorem~\ref{ro:sine} concerns the original Hilbert norm.

Thus exceptional sets on the interface are precisely those whose projections have $\gamma'$-measure zero. Each relatively open nonempty patch has positive perimeter since $A$ is injective and $\gamma'$ has full support. Indeed, the first finitely many coordinates have a positive density, and the remaining squared norm has arbitrarily small integral if we take sufficiently many coordinates. We shall use two consequences of the product formula. First, writing $z_j=\langle z,e_j\rangle$,
\begin{equation}\label{ro:small-coordinates}
 J(z)^2:=\sum_{j\ge1}j^4z_j^2/r_j^2<\infty
 \quad\text{for almost every }z,
\end{equation}
since its integral is at most $\sum_j j^4r_j^6$. Second, let $L_n$ be the span of the first $n$ vectors of the \emph{full} eigenbasis of $A$. Almost every $z$ in a Borel set $Z\subset H_e$ is a Lebesgue density point of $Z\cap(z+L_n)$ in that section, simultaneously for all $n$. This follows from Fubini's theorem and the positivity of the finite-dimensional densities.

\subsection{An estimate for oscillating graphs}
Adding waves of height and wavelength $r_j$ in orthogonal directions may give an unbounded slope. A product in each summand will make the squares of the derivatives telescope. For an interval $I$ of positive integers and $1\le p\le\min I$ set
$$
 \theta_j=p(z_j/r_j+r_jy_j),\quad
 P_{j-1}=\prod_{i\in I,\ i<j}G_i(\theta_i),\quad
 T_I=\sum_{j\in I}r_j F_j(\theta_j)P_{j-1}.
$$
Here $y_j$ is the complex coordinate along $e_j$ and an empty product equals one. Suppose $F_j,G_j$ are holomorphic and uniformly bounded on $|\operatorname{Im}\theta|\le 2jr_j$, with
\begin{equation}\label{ro:product}
 |F_j'|^2+|G_j'|^2\le C(1-|G_j|^2+C_0jr_j).
\end{equation}
Then $T_I$ is holomorphic in $\|y\|<2$ and Lipschitz in $z$ in the supremum norm, with constant $Cp$ independent of $I$.

Indeed $|P_{j-1}|^2\le\prod_i(1+C_0ir_i)<\infty$, so the sum converges uniformly. Define the tail
$$
 A_j=\sum_{k\in I,\ k>j}r_kF_k(\theta_k)\prod_{j<i<k}G_i(\theta_i).
$$
We have $|A_j|\le Cr_j$. For finite $I$, differentiation gives
\begin{equation}\label{ro:derivative}
 \partial_{z_j}T_I=pP_{j-1}
 \left(F_j'(\theta_j)+G_j'(\theta_j)A_j/r_j\right).
\end{equation}
Squaring and summing gives the bound $Cp^2$, since $|P_{j-1}|^2(1-|G_j|^2)=|P_{j-1}|^2-|P_j|^2$ with $P_j=P_{j-1}G_j(\theta_j)$ and $\sum_j jr_j<\infty$. The differences telescope even though some may be negative for complex arguments. Uniform convergence gives the same Lipschitz bound on infinite intervals, and the tail formula gives \eqref{ro:derivative} in each fixed coordinate. At $y=0$ both examples have $|F_j|,|G_j|\le1$, hence $|A_j|\le r_j/3$.

\subsection{Proof of Theorem~\ref{ro:rough}}
We need functions whose derivatives of each fixed order tend rapidly to zero at the origin, although their values at one stay away from zero. Take $I=\mathbb N$, $p=1$ and
$$
 F_j(s)=\exp\left(-\frac{1}{s^2+j^{-2}}\right),\qquad G_j=1-F_j.
$$
Write $T(z)=T_I(z,0)$ and $g(z)=d(T(z)-T(0))$, where $d=c_0\delta$.

For $s=x+\mathrm i v$, $|v|\le1/(2j)$ and $w=x^2+j^{-2}$ we have
$$
 3w/4\le\operatorname{Re}(s^2+j^{-2})\le|s^2+j^{-2}|\le2w,
 \qquad |F_j(s)|\le e^{-c/w}.
$$
Thus $|F_j'(s)|^2\le Cw^{-3}|F_j(s)|^2\le C'|F_j(s)|$. On $|v|\le2jr_j\le1/(2j)$ we obtain \eqref{ro:product} from $|F_j(s)-F_j(x)|\le Cjr_j$ and $F_j(x)\le1-G_j(x)^2$. Taking $c_0$ small gives $\mathrm{Lip}(g)\le\delta$ and Lipschitz dependence of $g_z$ on $z$. Hence $V$ and $u$ are Lipschitz in the original norm.

At $x\in\Sigma$ the differentials of $V$ on $\mathbb Re\oplus L_n$ agree on overlaps and are uniformly bounded. By density they determine a continuous linear form $\ell_x$ on $H$ \cite{Botelho}. Approximating $y$ by its finite projections gives
$$
 \lim_{r\downarrow0}V(x+ry)/r=\ell_x(y),
$$
uniformly on compact sets by equicontinuity. Since $\ell_x(e)>0$, the limit for $u$ is a two-plane. Writing $\ell_x=\|\ell_x\|\langle\nu_x,\cdot\rangle$ with $\|\nu_x\|=1$, we recover from $\|D_QV(x)\|=1$ the jump law
$$
 \langle Q\nu_x,\nu_x\rangle\,\|\ell_x\|^2(a^2-b^2)=2\alpha M .
$$

\smallskip
\noindent\emph{Failure of flatness.}
Fix $z$ with $J(z)<\infty$ and put $s_j=z_j/r_j$. Eventually $|s_j|\le1/j$, whence $F_j(s_j)\le e^{-j^2/2}$ and $P_\infty=\prod_j(1-F_j(s_j))>0$. For the centered difference $\Delta_j=g(z+r_je_j)+g(z-r_je_j)-2g(z)$ we have
$$
 \frac{\Delta_j}{r_j}
 =dP_{j-1}(1-A_j/r_j)
   \big(F_j(s_j+1)+F_j(s_j-1)-2F_j(s_j)\big).
$$
The last factor tends to $2\exp(-1)$. Thus $\liminf_j\Delta_j/r_j\ge cdP_\infty>0$.

Suppose an affine hyperplane with unit normal $\tau e+v$, $v\in H_e$, approximates $\Sigma$ within $2\eta r_j$ in $B_{2r_j}(X(z))\subset D$. This ball contains all graph points over displacements of length $r_j$. Subtracting the signed distance at the center gives $\|v\|\le\delta|\tau|+4\eta$. For $\delta\le1/4$ and $\eta\le1/16$ we obtain $|\tau|\ge1/2$. Taking the centered difference of the signed distance now gives $|\tau\Delta_j|\le8\eta r_j$. Thus $\eta$ stays bounded away from zero. Given any small $r$, choose $2r_j\le r<8r_j$. Since $B_{2r_j}(X(z))\subset B_r(X(z))$ and $r_j>r/8$, this proves the lower bound in Theorem~\ref{ro:rough}. On a $C^1$ patch the tangent plane would give error $o(r)$ at every point, a contradiction since such a patch has positive perimeter. There must, however, be exceptional points. By Preiss \cite{Preiss90}, $g$ is Fr\'echet differentiable on a dense set.

\begin{corollary}\label{ro:smooth}
Up to a set of Gaussian perimeter zero, the interface constructed in Theorem~\ref{ro:rough} is covered by countably many $C^\infty$ graphs. Every real analytic hypersurface meets it in a set of perimeter zero.
\end{corollary}

\begin{proof}
The sets
$$
 K_N=\{z:|z_j|\le r_j/(2j)\ \text{for }j>N\}
$$
exhaust a set of full measure by \eqref{ro:small-coordinates}. Choose a smooth cutoff $\chi$ supported in $[-1,1]$ and equal to one on $[-1/2,1/2]$. For $j>N$ replace $F_j(s)$ throughout $T$ by $\chi(js)F_j(s)$, leaving $T(0)$ in the definition of $g$ unchanged. This preserves $g$ on $K_N$. By Cauchy's estimate on circles of radius $1/(4j)$ about $|s|\le1/j$ on the real axis,
$$
 \left\|\frac{d^k}{dt^k}[\chi(jt/r_j)F_j(t/r_j)]\right\|_\infty
 \le C_k(j/r_j)^k e^{-cj^2}.
$$
These bounds are summable for each $k$. In the submultiplicative norm $\sum_{l=0}^k\|D^l\cdot\|_\infty/l!$ the partial products of the modified $G_i$ are therefore bounded, and the series converges in every such norm.

Suppose now that a real analytic hypersurface meets $\Sigma$ in positive perimeter. By separability we can choose a chart with a real analytic defining function $\varphi$, $D\varphi\ne0$ on its zero set, and a base ball $U$ mapped by $X$ into the chart in $D$, such that $\varphi\circ X$ vanishes on a set of positive $\gamma'$-measure in $U$. Choose a simultaneous section density point $z$ of this set with $J(z)<\infty$. Each $L_n$ lies in the range of $S$ and $S^{-1}$ is bounded there. Hence $\varphi\circ X$ is real analytic on $U\cap(z+L_n)$ and vanishes on a set of positive Lebesgue measure in this section. It therefore vanishes throughout the section. By density, $X(U)$ lies in the hypersurface. Its tangent plane at $X(z)$ contradicts the lower bound just proved.
\end{proof}

\subsection{Proof of Theorem~\ref{ro:sine}}
This time we let the slopes increase. To keep the prescribed modulus $\omega$, we increase the frequency only after a sufficiently long interval of indices and start the product anew. The first wave in each interval then retains its full amplitude.

Take $1=N_1<N_2<\cdots$ and $I_m=[N_m,N_{m+1})\cap\mathbb N$. Use $p=m$, $F_j(s)=\sin s$, $G_j(s)=\sin^2s$ on $I_m$. Thus with $\theta_j=mz_j/r_j$ there,
$$
 g(z)=\delta\sum_{m\ge1}\sum_{j\in I_m}r_j\sin\theta_j
                  \prod_{N_m\le i<j}\sin^2\theta_i.
$$
In each $I_m$ both the products $P^{(m)}_{j-1}$ and the tails $A_j$ refer only to this interval. In particular $P^{(m)}_{N_m-1}=1$. Write $H_k$ for the sum over the first $k$ intervals in $g/\delta$, with $H_0=0$. Choose $N_m$ for $m\ge2$ so large that
\begin{equation}\label{ro:blocks}
 \omega(r_{N_m})\ge m^2r_{N_m},\qquad
 r_{N_m}\|D^2H_{m-2}\|_\infty\le1 .
\end{equation}
This is possible since $H_{m-2}$ is already determined by $N_{m-1}$.

On the real axis $|F_j'|^2+|G_j'|^2\le5(1-G_j^2)$. Boundedness through order two in $|\operatorname{Im}s|\le1$ gives \eqref{ro:product} on the required strips. Hence $\|g_z\|_\infty\le C\delta$. If $r_{j+1}<s=\|z-z'\|\le r_j$ and $j\in I_m$, we have $m^2s\le\omega(s)$ for $m\ge2$ by concavity and \eqref{ro:blocks}. Estimating the first $j$ terms by their Lipschitz bounds yields
$$
 \|g_z-g_{z'}\|_\infty
 \le C\delta\left(s\sum_{k=1}^m k+r_{j+1}\right)
 \le C'\delta\,\omega(s),
$$
enlarging the constant for $s\ge r_{N_2}$. This gives the stated modulus for both $g$ and $u$.

\smallskip
\noindent\emph{Growth in balls.}
At every $x=X(z)\in\Sigma$ we claim that
$$
 \lim_{s\downarrow0}\frac1s\sup_{\|v\|<s,\,v\in H_e}|g(z+v)-g(z)|=\infty,
 \qquad
 \lim_{s\downarrow0}\frac1s\sup_{B_s(x)}|u|=\infty .
$$
The second limit follows from the first since $|u(x+v)|\ge c|g(z+v)-g(z)|$ for small $v\in H_e$ by vertical monotonicity. By \eqref{ro:derivative}, for $j\in I_m$,
$$
 d_j:=\partial_{z_j}g(z)=\delta m P^{(m)}_{j-1}\cos\theta_j
       (1+2\sin\theta_j\,A_j/r_j),\qquad |A_j|\le r_j/3 .
$$
If $\sum_j d_j^2=\infty$, the first lower limit dominates the norm of the differential of $g$ on each finite section, and is therefore infinite. Otherwise,
$$
 1-(P^{(m)}_{N_{m+1}-1})^2
 \le2\sum_{j\in I_m}(P^{(m)}_{j-1})^2\cos^2\theta_j
 \le\frac{18}{\delta^2m^2}\sum_{j\in I_m}d_j^2
$$
by telescoping and using $1-\sin^4\theta\le2\cos^2\theta$. Hence $P^{(m)}_{j-1}\ge1/2$ throughout all late intervals. Fix $L>0$ and choose $Ls\le r_j<4Ls$. Varying $z_j$ by at most $\pi r_j/m$ changes $\sin\theta_j$ by at least one for a suitable choice of increment. The change in $g$ is at least $\delta P^{(m)}_{j-1}(r_j-|A_j|)\ge\delta Ls/3$. Since $m\to\infty$ as $s\downarrow0$, this increment is smaller than $s$ eventually. Now let $L$ increase.

No sequence $s_i\downarrow0$ can therefore give blow-ups converging uniformly on compact sets. Indeed, applying the growth estimate with factor $k^2$ at radius $s_i/k$, pass to a subsequence with $\sup_{B_{s_{i_k}/k}(x)}|u|>ks_{i_k}$. Choose $h_k$ with $\|h_k\|<1/k$ and $|u(x+s_{i_k}h_k)|/s_{i_k}>k$. The directions $h_k$ together with zero form a compact set.

\smallskip
\noindent\emph{Intersections with Lipschitz graphs.}
At every $z$ with $J(z)<\infty$, $\theta_{N_m}\to0$, so $|d_{N_m}|\ge\delta m/6$ eventually. The sequence of coordinate derivatives is therefore not square summable, so $D_Ag(z)=\sum_j\sqrt{\lambda_j}\,d_je_j$ lies outside $A^{1/2}H_e$ and the representative $h_x$ outside $Q^{1/2}H$. More importantly, the union of the tangent spaces to the sectional graphs,
\begin{equation}\label{ro:secants}
 \bigcup_n\{v+D(g|_{z+L_n})(z)[v]e:v\in L_n\},
\end{equation}
is dense in $H$. Indeed, a vector $\tau e+w$ perpendicular to this increasing union satisfies $\langle w,e_j\rangle=-\tau d_j$ and has zero components in all unused horizontal directions. Square summability forces $\tau=0$ and then $w=0$. The density follows by orthogonal projection \cite{Botelho}.

For $v\in L_n$ write $\ell(v)=D(g|_{z+L_n})(z)[v]$. For every such $v$,
$$
 \frac{\dist(x+r(v+\ell(v)e),\Sigma)}r
 \le\frac{|g(z+rv)-g(z)-r\ell(v)|}r\longrightarrow0 .
$$
Since $r^{-1}\dist(x+r\,\cdot,\Sigma)$ is $1$-Lipschitz, density gives convergence to zero uniformly on compact subsets of $H$.

Consider a locally Lipschitz graph over an open subset of a proper closed subspace $L$, with values in $L^\perp$. Restricting to closed balls in its domain and using separability, we can cover it by countably many closed pieces on each of which every difference $w$ satisfies
$$
 \|\operatorname{proj}_{L^\perp}w\|\le C\|\operatorname{proj}_Lw\|.
$$
If a piece met $\Sigma$ in positive perimeter, the projection $Z$ of the intersection onto $H_e$ would have a simultaneous section density point $z$ with $J(z)<\infty$. For each $v\in L_n$ we can find $s_k\downarrow0$ and $v_k\in L_n$ tending to $v$ with $z+s_kv_k\in Z$. Indeed, balls in the section of radius $s_k/k$ about $z+s_kv$ must meet $Z$ for $s_k$ sufficiently small. Applying the inequality to $X(z+s_kv_k)-X(z)$ and dividing by $s_k$ gives the same inequality on \eqref{ro:secants}, hence throughout $H$. Taking a nonzero $w\in L^\perp$ gives a contradiction.

\smallskip
\noindent\emph{Flatness.}
We construct the approximating planes from the first derivatives of the preceding blocks. For $m\ge3$ and $r_{N_{m+1}}<r\le r_{N_m}$ put
$$
 p_m=\sum_{k=1}^{m-2} k e_{N_k},\qquad
 \ell_m=\sqrt{1+\delta^2\|p_m\|^2},\qquad
 n_m=(e-\delta p_m)/\ell_m .
$$
For $k\le m-2$, the derivative of $H_{m-2}$ in the first coordinate $i=N_k$ of $I_k$ differs from $k$ by at most $Ck|\theta_i|$. The other derivatives on $I_k$ have squared sum at most $Ck^2\sin^4\theta_i$, since the telescoping estimate starts at $P_i^2=\sin^4\theta_i$. Thus
$$
 \|DH_{m-2}(z)-p_m\|^2\le C\sum_k k^2|\theta_{N_k}|^2\le CJ(z)^2.
$$
For $\|v\|\le2r$, Taylor's formula and \eqref{ro:blocks} give
\begin{equation}\label{ro:linear}
 |g(z+v)-g(z)-\delta\langle p_m,v\rangle|
 \le C\delta r(m+J(z)).
\end{equation}
Indeed the quadratic error is at most $2\delta r$, the next two intervals contribute at most $C\delta mr$ by the Lipschitz estimate, and the tail at most $C\delta r_{N_{m+1}}$.

The vertical error in \eqref{ro:linear} may well exceed $r$. To estimate the distance to $\Pi_{x,r}=x+n_m^\perp$ we must divide by $\ell_m\sim\delta m^{3/2}/\sqrt3$. Thus, for $J(z)<\infty$ and $m\ge J(z)$ sufficiently large,
$$
 \sup_{y\in\Sigma\cap B_r(x)}\dist(y,\Pi_{x,r})
 \le\frac{C\delta r(m+J(z))}{\ell_m}\le\frac{C'r}{\sqrt m}.
$$
Conversely, fix $y\in\Pi_{x,r}\cap B_r(x)$. At $y\pm C''rn_m/\sqrt m$ the linear part of the defining function $te+w\mapsto t-g(w)$ in \eqref{ro:linear} is $\pm C''r\ell_m/\sqrt m$. For $C''$ large these terms dominate the error, so the defining function has opposite signs at the two points. Both lie in $B_{2r}(x)\subset D$ for large $m$. The segment between them meets $\Sigma$, which proves the reverse bound in \eqref{ro:bilateral}.

\smallskip\noindent
\emph{The normals.}
The conclusion about the normals holds even at the exceptional points left out of the flatness argument. Fix $x=X(z)\in\Sigma$. Let $r_i\downarrow0$ and suppose that $\Sigma\cap B_{r_i}(x)$ lies within $o(r_i)$ of an affine hyperplane with unit normal $\tau_i$. Fix $0<\eta<1/2$. By the growth proved above and continuity along segments, for all large $i$ we can choose $\|v_i\|<\eta r_i$ in $H_e$ with
$$
 |g(z+v_i)-g(z)|=r_i/2 .
$$
Both $x$ and $X(z+v_i)$ lie in $B_{r_i}(x)$. Subtracting their signed distances to the plane gives $|\langle\tau_i,e\rangle|\le2\eta+o(1)$. Letting $\eta\downarrow0$ proves $\langle\tau_i,e\rangle\to0$.

Now fix $v\in L_n$ and choose $c>0$ with $c\|v+\ell(v)e\|<1/2$. The points
$$
 X(z+cr_iv)=x+cr_i(v+\ell(v)e)+o(r_i)
$$
also lie in $B_{r_i}(x)$ for large $i$. Subtracting signed distances once more gives $\langle\tau_i,v\rangle\to0$. Density of the finite sections and $\|\tau_i\|=1$ yield $\tau_i\rightharpoonup0$.

When $J(z)<\infty$, every unit $v\perp n_m$ gives a point $x+r_iv/2$ within $o(r_i)$ of $\Sigma$ by \eqref{ro:bilateral}, uniformly in $v$, where $m$ corresponds to $r_i$. Hence the projection of $\tau_i$ onto $n_m^\perp$ tends to zero in norm. Thus $\min\{\|\tau_i-n_m\|,\|\tau_i+n_m\|\}\to0$.

\subsection{Blow-ups in Gaussian measure}\label{ro:gauss}
In both examples the blow-ups converge at every free boundary point in $L^p(\gamma)$ for $1\le p<\infty$, even though in Theorem~\ref{ro:sine} no subsequence converges uniformly on compact sets.

Fix $x=X(z)$. Write $y=te+S\zeta$ with $t,\zeta$ independent centered Gaussians of covariances $q,\widehat A$. Then $y$ has law $\gamma$. Since $S$ is diagonal and injective, coordinate division recovers $\zeta$ measurably. On the subspace of full measure $\mathbb Re\oplus S H_e$ put
$$
 Z_x(y)=\frac{t-Dg_z(0)[\zeta]}{\sqrt{q+\|D_Ag(z)\|^2}} .
$$
Since $V$ vanishes on the graph, $V_t>0$ and $\|D_QV(x)\|=1$, this is the differential of $V$ on the slice. Its law is standard normal by $A^{1/2}=S(\widehat A)^{1/2}$.

Extend $u$ and $u_\varepsilon$ by zero outside $D$. Taylor's formula on the slice and the Lipschitz continuity of $P_{a,b}$ give
$$
 \left|\frac{u(x+ry)}r-P_{a,b}(Z_x(y))\right|
 \le C_xr\big(t^2+\|\zeta\|^2\big).
$$
Outside the Taylor neighborhood the bound follows from boundedness of $u$ and linear growth of the profile. Applying the triangle inequality to the squared coordinates gives $\|t^2+\|\zeta\|^2\|_{L^p}\le C_p(q+\Tr\widehat A)$. Thus the error is $O_{x,p}(r)$ in $L^p(\gamma)$. For the perturbed solutions Theorem~\ref{rc:signed} gives
$$
 \left\|\frac{u_\varepsilon(x+r\,\cdot)}r-P_{a,b}(Z_x)\right\|_{L^p(\gamma)}
 \le C_{x,p}\left(r+\frac{\varepsilon}{r}\right).
$$

In Theorem~\ref{ro:rough}, $Z_x$ agrees with the continuous linear functional $\ell_x$. In Theorem~\ref{ro:sine}, at every point with $J(z)<\infty$, it has no continuous linear representative on $H$. Indeed, equality almost everywhere would give equality of the two continuous linear forms in $(t,\zeta)$ by full support. Comparing coordinates would then force $(d_j)\in\ell^2$.

For the global epigraph $E$ the threshold in $t$ for $x+ry\in E$ satisfies
$$
 \left|\frac{g(z+rS\zeta)-g(z)}r-Dg_z(0)[\zeta]\right|
 \le Cr\|\zeta\|^2,
$$
since the slice second derivatives are uniformly bounded at all real centers. Integration against the bounded density $\rho_q$ gives
$$
 \gamma\big(((E-x)/r)\mathbin{\triangle}\{Z_x>0\}\big)\le Cr\Tr\widehat A .
$$
The rescaling in \cite[Theorem~1.1]{AFR} is centered at $\sqrt{1-r^2}\,x$. By \eqref{pe:graph} we may write $z=S\xi$ for almost every $x=X(z)$ with respect to perimeter. The uniform bound on the slice derivatives shows that this shift moves the threshold by at most $Cr(|g(z)|+\|\xi\|)$. Since $\int\|S^{-1}z\|^2\,d\gamma'(z)=\Tr\widehat A$, the error remains $O(r)$ after integration against perimeter.

\smallskip
In both examples we prescribed the free boundary. The more difficult problem goes in the opposite direction. Given only the Dirichlet data, can one pass from flatness at a single scale to a two-plane expansion? Theorem~\ref{gr:trace} suggests looking for such an improvement on the intrinsic balls $\{x+Q^{1/2}h:\|h\|<r\}$.

\goodbreak

\section*{Acknowledgments and Declarations}

\noindent{ \bf Funding} D.M.P. acknowledges support from CNPq, Brazil, through grants 406457/2023-9, 403964/2024-5 and 305807/2025-0. E.V.T. was partially supported by the Grayce B.\ Kerr Chair funds at Oklahoma State University and by King Abdullah University of Science and Technology through Award PRFS-2024-CRG12-6430.2. E.V.T. also acknowledges support from the DARPA Exponentiating Mathematics program through Agreement No.\ HR0011262E029, \emph{A Human-Centered Framework for AI-Mathematician Collaboration in Research-Level Mathematics}. The views, opinions and findings expressed in this article are those of the authors and do not necessarily reflect the official views or policies of the Department of Defense or the United States Government.

\smallskip
\noindent{\bf AI assistance.}
The authors formulated the problems studied in this article and proposed the mathematical ideas that guided the investigation. ChatGPT (OpenAI) was used to stress-test intermediate steps, explore possible obstructions, develop and refine arguments, and assist in the preparation of the manuscript. In Section~\ref{gr:sharp} it helped us refine the radial example of \cite{NST} and suggested a finer cutoff leading to an improved constant of the second term of Theorem \ref{gr:trace}. The stability estimate for the inverse problem in Section~\ref{rc:sec} was first suggested by ChatGPT. All suggestions were regarded as provisional and thoroughly verified by the authors, who assume full responsibility for the results, their proofs and their presentation.


\begin{thebibliography}{99}

\bibitem{AAC} N. Aguilera, H. W. Alt and L. A. Caffarelli, An optimization problem with volume constraint, \emph{SIAM J. Control Optim.} \textbf{24} (1986), 191--198.

\bibitem{ACS} N. E. Aguilera, L. A. Caffarelli and J. Spruck, An optimization problem in heat conduction, \emph{Ann. Scuola Norm. Sup. Pisa Cl. Sci.} (4) \textbf{14} (1987), 355--387.

\bibitem{AC} H. W. Alt and L. A. Caffarelli, Existence and regularity for a minimum problem with free boundary, \emph{J. Reine Angew. Math.} \textbf{325} (1981), 105--144.

\bibitem{ACF} H. W. Alt, L. A. Caffarelli and A. Friedman, Variational problems with two phases and their free boundaries, \emph{Trans. Amer. Math. Soc.} \textbf{282} (1984), 431--461.

\bibitem{AFR} L. Ambrosio, A. Figalli and E. Runa, On sets of finite perimeter in Wiener spaces: reduced boundary and convergence to halfspaces, \emph{Atti Accad. Naz. Lincei Rend. Lincei Mat. Appl.} \textbf{24} (2013), 111--122.

\bibitem{AMMP} L. Ambrosio, M. Miranda Jr., S. Maniglia and D. Pallara, BV functions in abstract Wiener spaces, \emph{J. Funct. Anal.} \textbf{258} (2010), 785--813.

\bibitem{AMP} L. Ambrosio, M. Miranda Jr. and D. Pallara, Sets with finite perimeter in Wiener spaces, perimeter measure and boundary rectifiability, \emph{Discrete Contin. Dyn. Syst.} \textbf{28} (2010), 591--606.

\bibitem{ART} D. J. Ara\'ujo, G. C. Ricarte and E. V. Teixeira, Singularly perturbed equations of degenerate type, \emph{Ann. Inst. H. Poincar\'e C Anal. Non Lin\'eaire} \textbf{34} (2017), 655--678.

\bibitem{AST} D. J. Ara\'ujo, A. O. Sobral and E. V. Teixeira, Regularity in diffusion models with gradient activation, \emph{J. Funct. Anal.} \textbf{289} (2025), Paper No.~111147.

\bibitem{AT} D. Ara\'ujo and E. V. Teixeira, Geometric approach to nonvariational singular elliptic equations, \emph{Arch. Ration. Mech. Anal.} \textbf{209} (2013), 1019--1054.

\bibitem{BCN} H. Berestycki, L. A. Caffarelli and L. Nirenberg, Uniform estimates for regularization of free boundary problems, in \emph{Analysis and Partial Differential Equations}, Lecture Notes in Pure and Appl. Math. \textbf{122}, Marcel Dekker, New York, 1990, 567--619.

\bibitem{BCPR} H. Berestycki, I. Capuzzo Dolcetta, A. Porretta and L. Rossi, Maximum principle and generalized principal eigenvalue for degenerate elliptic operators, \emph{J. Math. Pures Appl.} (9) \textbf{103} (2015), 1276--1293.

\bibitem{BNV} H. Berestycki, L. Nirenberg and S. R. S. Varadhan, The principal eigenvalue and maximum principle for second-order elliptic operators in general domains, \emph{Comm. Pure Appl. Math.} \textbf{47} (1994), 47--92.

\bibitem{BPT} V. I. Bogachev, E. Priola and N. A. Tolmachev, On Fr\'echet differentiability of Lipschitzian functions on spaces with Gaussian measures, \emph{Dokl. Math.} \textbf{75} (2007), 353--357.

\bibitem{BP} J. M. Borwein and D. Preiss, A smooth variational principle with applications to subdifferentiability and to differentiability of convex functions, \emph{Trans. Amer. Math. Soc.} \textbf{303} (1987), 517--527.

\bibitem{Botelho} G. Botelho, D. Pellegrino and E. Teixeira, \emph{Introduction to Functional Analysis}, Universitext, Springer, Cham, 2025, xiii+340 pp.

\bibitem{Caf} L. A. Caffarelli, A Harnack inequality approach to the regularity of free boundaries. Part I. Lipschitz free boundaries are $C^{1,\alpha}$, \emph{Rev. Mat. Iberoam.} \textbf{3} (1987), 139--162.

\bibitem{CafII} L. A. Caffarelli, A Harnack inequality approach to the regularity of free boundaries. Part II. Flat free boundaries are Lipschitz, \emph{Comm. Pure Appl. Math.} \textbf{42} (1989), 55--78.

\bibitem{CafSP} L. A. Caffarelli, Uniform Lipschitz regularity of a singular perturbation problem, \emph{Differential Integral Equations} \textbf{8} (1995), 1585--1590.

\bibitem{CJK} L. A. Caffarelli, D. Jerison and C. E. Kenig, Some new monotonicity theorems with applications to free boundary problems, \emph{Ann. of Math.} (2) \textbf{155} (2002), 369--404.

\bibitem{CIL} M. G. Crandall, H. Ishii and P.-L. Lions, User's guide to viscosity solutions of second order partial differential equations, \emph{Bull. Amer. Math. Soc. (N.S.)} \textbf{27} (1992), 1--67.

\bibitem{CKS} M. G. Crandall, M. Kocan and A. \'Swi{\k{e}}ch, On partial sup-convolutions, a lemma of P. L. Lions and viscosity solutions in Hilbert spaces, \emph{Adv. Math. Sci. Appl.} \textbf{3} (1993/94), 1--15.

\bibitem{DPZ} G. Da Prato and J. Zabczyk, \emph{Second Order Partial Differential Equations in Hilbert Spaces}, London Math. Soc. Lecture Note Ser. \textbf{293}, Cambridge University Press, Cambridge, 2002.

\bibitem{DPSV} G. De Philippis, L. Spolaor and B. Velichkov, Regularity of the free boundary for the two-phase Bernoulli problem, \emph{Invent. Math.} \textbf{225} (2021), 347--394.

\bibitem{DSS} D. De Silva and O. Savin, Lipschitz regularity of solutions to two-phase free boundary problems, \emph{Int. Math. Res. Not. IMRN} (2019), no.~7, 2204--2222.

\bibitem{Dineen} S. Dineen, \emph{Complex Analysis on Infinite Dimensional Spaces}, Springer Monographs in Mathematics, Springer-Verlag, London, 1999.

\bibitem{PT} D. dos Prazeres and E. V. Teixeira, Cavity problems in discontinuous media, \emph{Calc. Var. Partial Differential Equations} \textbf{55} (2016), Paper No.~10.

\bibitem{GN} M. Goldman and M. Novaga, Approximation and relaxation of perimeter in the Wiener space, \emph{Ann. Inst. H. Poincar\'e C Anal. Non Lin\'eaire} \textbf{29} (2012), 525--544.

\bibitem{Hino} M. Hino, Sets of finite perimeter and the Hausdorff--Gauss measure on the Wiener space, \emph{J. Funct. Anal.} \textbf{258} (2010), 1656--1681.

\bibitem{Kar} A. Karakhanyan, Regularity for the two-phase singular perturbation problems, \emph{Proc. Lond. Math. Soc.} (3) \textbf{123} (2021), 433--459.

\bibitem{LW} C. Lederman and N. Wolanski, Viscosity solutions and regularity of the free boundary for the limit of an elliptic two phase singular perturbation problem, \emph{Ann. Scuola Norm. Sup. Pisa Cl. Sci.} (4) \textbf{27} (1998), 253--288.

\bibitem{Modica} L. Modica, A gradient bound and a Liouville theorem for nonlinear Poisson equations, \emph{Comm. Pure Appl. Math.} \textbf{38} (1985), 679--684.

\bibitem{MQT} M. Montenegro, O. S. de Queiroz and E. V. Teixeira, Existence and regularity properties of non-isotropic singular elliptic equations, \emph{Math. Ann.} \textbf{351} (2011), 215--250.

\bibitem{MoT} M. Montenegro and E. V. Teixeira, Gradient estimates for viscosity solutions of singular fully nonlinear elliptic equations, \emph{J. Funct. Anal.} \textbf{259} (2010), 428--452.

\bibitem{MT} D. R. Moreira and E. V. Teixeira, A singular perturbation free boundary problem for elliptic equations in divergence form, \emph{Calc. Var. Partial Differential Equations} \textbf{29} (2007), 161--190.

\bibitem{NST} T. M. Nascimento, A. Sobral and E. V. Teixeira, Uniform Lipschitz regularity for two-phase singularly perturbed fully nonlinear elliptic equations, preprint (2026), \href{https://arxiv.org/abs/2608.16653}{arXiv:2608.16653}.

\bibitem{Preiss82} D. Preiss, G\^ateaux differentiable Lipschitz functions need not be Fr\'echet differentiable on a residual subset, \emph{Rend. Circ. Mat. Palermo} (2) Suppl. No. 2 (1982), 217--222.

\bibitem{Preiss90} D. Preiss, Differentiability of Lipschitz functions on Banach spaces, \emph{J. Funct. Anal.} \textbf{91} (1990), 312--345.

\bibitem{RT} G. C. Ricarte and E. V. Teixeira, Fully nonlinear singularly perturbed equations and asymptotic free boundaries, \emph{J. Funct. Anal.} \textbf{261} (2011), 1624--1673.

\bibitem{ST} A. \'Swi{\k{e}}ch and E. V. Teixeira, Regularity for obstacle problems in infinite dimensional Hilbert spaces, \emph{Adv. Math.} \textbf{220} (2009), 964--983.

\bibitem{T05} E. V. Teixeira, The nonlinear optimization problem in heat conduction, \emph{Calc. Var. Partial Differential Equations} \textbf{24} (2005), 21--46.

\bibitem{T06} E. V. Teixeira, Optimal regularity of viscosity solutions of fully nonlinear singular equations and their limiting free boundary problems, \emph{Mat. Contemp.} \textbf{30} (2006), 217--237.

\bibitem{T08} E. V. Teixeira, A variational treatment for general elliptic equations of the flame propagation type: regularity of the free boundary, \emph{Ann. Inst. H. Poincar\'e C Anal. Non Lin\'eaire} \textbf{25} (2008), 633--658.

\bibitem{T10} E. V. Teixeira, Optimal design problems in rough inhomogeneous media: existence theory, \emph{Amer. J. Math.} \textbf{132} (2010), 1445--1492.

\end{thebibliography}
\end{document}